\documentclass[3p]{elsarticle}
\usepackage{amsfonts,amsmath,amsthm,amssymb}
\usepackage{fullpage,lineno,setspace, nicefrac, subcaption, caption}
\usepackage{mathrsfs}
\usepackage{mathtools}
\usepackage{aliascnt}
\usepackage{cases}
\usepackage{tikz}
\usetikzlibrary{automata,arrows,positioning,calc}
\usepackage[mathscr]{eucal}
\usepackage{hyperref}
\usepackage{bm}
\usepackage{todonotes}
\usepackage{enumitem}
\usepackage{multicol}
\usepackage{bbm}
\usepackage{booktabs}
\usepackage{bbold}
\usepackage[nameinlink, capitalize]{cleveref}

\DeclareGraphicsExtensions{.png,.jpeg,.jpg,.pdf}
\graphicspath{{./Figures/}}

\newtheorem{theorem}{Theorem}[section]
\newaliascnt{proposition}{theorem}

\aliascntresetthe{proposition}

\newaliascnt{corollary}{theorem}

\aliascntresetthe{corollary}

\newaliascnt{lemma}{theorem}
\newtheorem{lemma}[lemma]{Lemma}
\aliascntresetthe{lemma}

\newaliascnt{assumption}{theorem}

\aliascntresetthe{assumption}

\newaliascnt{definition}{theorem}
\newtheorem{definition}[definition]{Definition}
\aliascntresetthe{definition}

\newaliascnt{example}{theorem}

\aliascntresetthe{example}

\newaliascnt{remark}{theorem}
\newtheorem{remark}[remark]{Remark}
\aliascntresetthe{remark}

\crefname{proposition}{Proposition}{Propositions}
\crefname{corollary}{Corollary}{Corollaries}
\crefname{lemma}{Lemma}{Lemmas}
\crefname{assumption}{Assumption}{Assumptions}
\crefname{definition}{Definition}{Definitions}
\crefname{example}{Example}{Examples}
\crefname{remark}{Remark}{Remarks}

\newcommand{\R}{\mathbb{R}}

\newcommand{\expo}{\mathrm{e}}

\newcommand{\dd}{\;\mathrm d}

\usepackage{amsopn}

\newcommand{\nnorm}[1]{{\left\vert\kern-0.25ex\left\vert\kern-0.25ex\left\vert #1 \right\vert\kern-0.25ex\right\vert\kern-0.25ex\right\vert}}

\renewcommand{\dd}{\mathrm{d}}

\date{\today}

\begin{document}
\begin{frontmatter}

\author[kfupm]{Fei Cao}
\ead{fei.cao@kfupm.edu.sa}

\author[amherst]{Xiaoqian Gong}
\ead{xgong@amherst.edu}

\author[rwth]{Michael Herty}
\ead{herty@igpm.rwth-aachen.de}

\author[amherst]{Jeffrey Sheng}
\ead{jsheng26@amherst.edu }



\title{Many-Particle Limit of a Second-Order Nonlocal Car-Following Model}
\begin{abstract}
In this paper, we propose a second order non-local car-following model in Eulerian position-velocity variables and derive an equivalent Lagrangian formulation in terms of specific volumes and conserved markers. Under the equal-marker assumption, we establish global well-posedness of the discrete Lagrangian system for bounded admissible initial data. Reconstruction of vehicle positions and velocities yields global Eulerian solutions, with uniqueness among solutions whose spacings remain uniformly bounded from above and away from zero on finite time intervals. We formally derive the corresponding non-local macroscopic systems in both Lagrangian and Eulerian coordinates and rigorously justify the many-particle limit as the common vehicle length tends to zero. We show that uniform bounds, spatial total variation estimates, and temporal regularity yield subsequential convergence to weak solutions in Lagrangian coordinates. Convergence of the coordinate maps and their inverses then transfers these results to Eulerian densities, velocities, and mass fluxes. The Eulerian limit is a weak solution on a moving traffic region whose boundary is transported by the flow. We also provide numerical experiments in support of our analytical bounds and the micro-to-macro convergence.
\end{abstract}
\end{frontmatter}
\tableofcontents

\section{Introduction}
Microscopic traffic flow models describe the motion and interactions of individual vehicles, typically through systems of ordinary differential
equations (ODEs). In first-order car-following models, velocities are prescribed directly as functions of vehicle positions or spacings. Second-order traffic flow models evolve both positions and velocities through acceleration laws that may depend on inter-vehicle spacings, relative velocities, and desired speeds. Classical examples include nonlinear follow-the-leader and optimal-velocity
models~\cite{bando1998analysis,gazis1961nonlinear,lazar2016review}. The additional velocity dynamics provide greater flexibility for
representing acceleration, braking, and transient speed adjustment. Mathematical properties of these models, including well-posedness and
physical admissibility, have been investigated in various settings~\cite{albeaik2022limitations,argall2002rigorous,cao2026analysis,gong2023well}.

In local models, each vehicle responds to its immediate leader. Nonlocal models incorporate information from several vehicles, allowing drivers' responses to depend on traffic conditions beyond the immediate leader. For example, the intelligent-driver model (IDM) in \cite{zong2021improved} uses information from multiple vehicles ahead and behind. Multi-anticipative extensions of the optimal-velocity model were developed by Lenz, Wagner, and Sollacher~\cite{LenzWagnerSollacher1999}, incorporating interactions with several vehicles ahead. Treiber, Kesting, and Helbing~\cite{TreiberKestingHelbing2006} further investigated spatial and temporal anticipation in microscopic acceleration models, together with
reaction delays and estimation errors. Downstream interactions provide a means of representing drivers' anticipation of conditions farther along the road. These considerations motivate the second-order nonlocal microscopic car-following model proposed and studied in this manuscript.

Macroscopic models describe traffic through aggregate quantities, such as density and mean velocity, governed by partial differential equations (PDEs) or coupled systems of PDEs. The Lighthill--Whitham--Richards (LWR) model~\cite{lighthill1955kinematic,richards1956shock} is a first-order
model consisting of a scalar conservation law for vehicle density, closed by a prescribed density--velocity relation. The Aw--Rascle--Zhang (ARZ) model~\cite{aw2000resurrection,zhang2002non} supplements mass conservation with transport of a Lagrangian marker. In conservative form, its second equation describes conservation of generalized momentum. Generalized ARZ models allow more flexible constitutive relations. Their empirical performance has also been studied: Fan, Herty, and Seibold ~\cite{FanHertySeibold2014} calibrated a generalized ARZ model using fundamental-diagram measurements and compared it with other traffic models using vehicle trajectory and sensor data.

Nonlocal macroscopic models incorporate spatial averages into their constitutive laws to represent downstream information. The choice of averaged quantity, such as density, velocity, or specific volume, affects both the resulting dynamics and their mathematical analysis. Keimer and Pflug~\cite{keimer2017existence} established existence, uniqueness, and regularity for a class of nonlocal balance laws, while Crippa and L\'ecureux-Mercier~\cite{crippa2013existence} proved existence and uniqueness of measure-valued solutions for systems of continuity
equations with nonlocal flow. A related question is the singular nonlocal-to-local limit, in which the interaction kernel concentrates at the origin; see, for instance~\cite{amadori2026systems,bressan2020traffic,colombo2023overview,keimer2019approximation}. This differs from the many-particle limit considered here, where the vehicle length tends to zero while the interaction kernel in Lagrangian coordinates remains fixed.

These continuum descriptions can be formulated in Lagrangian or Eulerian coordinates. Lagrangian coordinates follow vehicle labels and naturally describe specific volumes, whereas Eulerian coordinates describe density and velocity at physical road positions. For the microscopic model considered here, the position--velocity system admits an equivalent formulation in terms of normalized spacings and conserved Lagrangian
markers. These formulations provide the basis for our analysis of the microscopic dynamics and their many-particle limits.

The connection between microscopic and macroscopic traffic models has also been studied rigorously among the literature. For instance,
Rossi~\cite{rossi2014justification} derived an LWR-type model from a first-order follow-the-leader description as the number of vehicles increases with fixed total mass. Di Francesco and Rosini~\cite{di2015rigorous} established a many-particle approximation of entropy solutions to scalar conservation laws using compactness estimates and the Wasserstein distance. For second-order models, Aw et al.~\cite{aw2002derivation} derived the Aw--Rascle continuum system from a time-discretized microscopic model in the homogeneous case, under an appropriate space--time scaling limit. Di Francesco, Fagioli, and Rosini~\cite{DiFrancescoFagioliRosini2017} establish convergence of a multi-population follow-the-leader approximation to weak solutions of the ARZ system, including configurations with vacuum. Their analysis relies on uniform BV estimates on the discrete vehicle velocities.

In the nonlocal setting, Goatin and Rossi~\cite{GoatinRossi2017} establish well-posedness for a traffic equation whose velocity depends on downstream density through a nonlocal interaction kernel, and prove convergence of a particle approximation. For a nonlocal generalized Aw--Rascle model, Chiarello, Friedrich, Goatin, and G\"ottlich~\cite{ChiarelloEtAl2020} prove convergence of a follow-the-leader approximation to weak solutions using uniform boundedness and total variation estimates. Holden and Risebro~\cite{HoldenRisebro2024} study a nonlocal follow-the-leader model involving several vehicles ahead and the vehicle immediately behind. They prove convergence to the local LWR equation as the vehicle length tends to zero while the number of interacting neighbors remains fixed. This result highlights the role of the interaction scaling in determining whether nonlocality persists in the macroscopic limit. On the other hand, the work of Coclite, Karlsen, and Risebro~\cite{CocliteKarlsenRisebro2024} investigated a nonlocal Lagrangian model based on averages of specific volumes, weighted harmonic means of downstream densities, and established well-posedness under suitable asymptotic limit. The equal-marker velocity law considered in the present paper shares a similar averaged-specific-volume structure.

The interaction law proposed in this work combines nonlocal information about both velocities and positions: a weighted sum of downstream velocity differences drives the acceleration, while a weighted sum of inter-vehicle spacings determines its sensitivity through a nonlinear denominator. Using the same weights in both terms yields conserved Lagrangian markers and an equivalent formulation in terms of specific volumes and markers.

Under the equal-marker assumption, we establish global well-posedness of the microscopic Lagrangian system for bounded admissible initial data and prove preservation of lower and upper specific-volume bounds. Reconstruction then yields global classical solutions in position--velocity variables, with uniqueness among solutions whose spacings remain uniformly bounded from above and away from zero on finite time intervals. We also formally derive the corresponding macroscopic systems and rigorously justify the many-particle limit in both coordinate systems. We rely on suitable uniform bounds, spatial total variation estimates, and temporal regularity to establish subsequential convergence to a weak Lagrangian solution. Then we show that convergence of the coordinate maps and their inverses allows us to transfer these results to Eulerian densities, velocities, and mass fluxes on a traffic region whose boundary moves with the flow. In addition, numerical simulations are provided to illustrate the analytical bounds and the micro-to-macro convergence.

The rest of this paper is organized as follows. In \cref{sec_micro_models}, we introduce the microscopic car-following model, derive its Lagrangian formulation, and establish well-posedness of the microscopic dynamical system. \Cref{sec_macro_lim} is devoted to the formal derivation of the corresponding macroscopic systems of PDEs, after which we rigorously justify the many-particle limit as the common vehicle length tends to zero, in both Lagrangian and Eulerian coordinates. We present related numerical simulation results in \cref{sec_num} to illustrate our theoretical results. Finally, \cref{sec:future_work} concludes this paper and outlines several promising directions for future research endeavors.

\section{Non-local microscopic car-following model}
\label{sec_micro_models}
\subsection{The non-local microscopic model}
We consider the following second-order non-local microscopic car-following dynamics:
\begin{equation}\label{eq:ODEs}
\begin{aligned}
\dot{x}_i(t) &= v_i(t), && i \in \mathbb{N}_0,\ t \in \mathbb{R}_{\geq 0},\\
\dot{v}_i(t) &=
C_\gamma\,
\frac{
\sum\limits_{k=i}^{\infty} \eta_{k-i}\,\bigl(v_{k+1}(t)-v_k(t)\bigr)
}{
\left(
\sum\limits_{k=i}^{\infty} \eta_{k-i}\,\bigl(x_{k+1}(t)-x_k(t)\bigr)
\right)^{\gamma+1}
},
&& i \in \mathbb{N}_0,\ t \in \mathbb{R}_{\geq 0}, \\
(x_i(0), v_i(0)) & = (x_{i,0}, v_{i, 0}) \in \mathbb{R} \times \mathbb{R}_{\geq 0}, && i \in \mathbb{N}_{0}.
\end{aligned}
\end{equation}
Here, $(x_i(t),v_i(t))$ denotes the position-velocity pair of vehicle $i \in \mathbb{N}_0 \coloneqq \{0,1,2,\dots\}$ at time $t \in \mathbb{R}_{\geq 0}$, $\gamma\in\mathbb{R}_{>0}$ is a fixed model parameter, and $C_\gamma\in\mathbb{R}_{>0}$ is a constant depending on $\gamma$ and the common vehicle length, \(\Delta X \in \mathbb{R}_{>0}\). The weights $\{\eta_k\}_{k \in \mathbb{N}_{0}}$ describe the spatial distribution of the non-local interactions among vehicles. In addition, we assume that there exists a smooth nonincreasing probability density function $\eta \colon \mathbb{R}_{\geq 0} \to \mathbb{R}_{\geq 0}$ such that
\begin{equation}\label{A1:eta_k}
\eta_k
=
\int_{k\Delta X}^{(k+1)\Delta X}\eta(s)\,\dd s,
\qquad k\in\mathbb{N}_0.
\end{equation}

\begin{remark}
\label{rem:eta}
Assumption~\cref{A1:eta_k} ensures that the weights \(\{\eta_k\}_{k \in \mathbb{N}_{0}}\) are nonnegative, nonincreasing, and normalized:
\[
\eta_k\geq 0,\qquad
\eta_{k+1}\leq\eta_k
\quad \text{for all } k\in\mathbb{N}_0,
\qquad
\sum_{k=0}^{\infty}\eta_k=1.
\]
Indeed, nonnegativity and normalization follow from the fact that \(\eta\) is a probability density, while monotonicity follows from
\[
\eta_{k+1}
=\int_{k\Delta X}^{(k+1)\Delta X}\eta(s+\Delta X)\,\dd s
\leq\int_{k\Delta X}^{(k+1)\Delta X}\eta(s)\,\dd s
=\eta_k.
\]
Moreover, summability implies that \(\eta_k\to 0\) as \(k\to\infty\),
and hence
\[
\sum_{k=0}^{\infty}(\eta_{k+1}-\eta_k)=-\eta_0.
\]
\end{remark}

For each $i\in\mathbb{N}_0$, vehicle $i+1$ is called the leader of vehicle $i$, while vehicle $i$ is called the follower of vehicle $i+1$. Throughout, we impose the assumptions on the interaction weights stated in \cref{A1:eta_k}
and choose the constant
\begin{equation}\label{A2:C_gamma}
C_\gamma \coloneqq (\Delta X)^\gamma.
\end{equation}

\begin{definition}[Classical Eulerian solution]
\label{def:sol}
A family of trajectories
$\{(x_i,v_i)\}_{i\in\mathbb{N}_0}$ satisfying
\[
x_i\in C^2([0,T]),
\qquad
v_i\in C^1([0,T])
\qquad
\text{for every }i\in\mathbb{N}_0\text{ and }T \in \mathbb{R}_{>0}
\]
is called a classical Eulerian solution of \eqref{eq:ODEs}
if, for each $i\in\mathbb{N}_0$, the series
\[
H_i(t)\coloneqq
\sum_{k=i}^{\infty}
\eta_{k-i}\bigl(x_{k+1}(t)-x_k(t)\bigr),
\qquad
G_i(t)\coloneqq
\sum_{k=i}^{\infty}
\eta_{k-i}\bigl(v_{k+1}(t)-v_k(t)\bigr)
\]
converge uniformly on $[0,T]$ for every $T \in \mathbb{R}_{>0}$,
with $H_i(t)>0$ for all $t \in \mathbb{R}_{\geq 0}$, and the integral identities
\[x_i(t)=x_{i,0}+\int_0^t v_i(s)\,\dd s, \qquad v_i(t)=v_{i,0}
+C_\gamma\int_0^t
\frac{G_i(s)}{(H_i(s))^{\gamma+1}}\,\dd s \]
hold for all $t \in \mathbb{R}_{\geq 0}$.
\end{definition}

\begin{remark}
For each $i\in\mathbb{N}_0$ and $T \in \mathbb{R}_{>0}$, uniform convergence
of the defining series gives $H_i,G_i\in C([0,T])$.
Since $H_i$ is positive,
\[
\min_{t\in[0,T]}H_i(t)>0.
\]
As $T \in \mathbb{R}_{>0}$ is arbitrary, the map
$t\mapsto G_i(t)/H_i(t)^{\gamma+1}$
is continuous on $\mathbb{R}_{\geq 0}$.
Consequently, the integral identities are equivalent to
\eqref{eq:ODEs} holding pointwise together with the
prescribed initial conditions.
All regularity and convergence requirements are imposed
for each fixed vehicle index $i$; no uniformity in $i$ is required.
\end{remark}

For each $i\in\mathbb{N}_0$, we introduce
\begin{equation}\label{eq:micro_variables}
h_i \coloneqq x_{i+1}-x_i,
\qquad
\rho_i \coloneqq \frac{\Delta X}{h_i},
\qquad
\tau_i \coloneqq \frac{1}{\rho_i}=\frac{h_i}{\Delta X},
\qquad
\bar{\tau}_i \coloneqq \sum\limits_{k=i}^{\infty}\eta_{k-i}\,\tau_k.
\end{equation}
Here, $h_i, \, i \in \mathbb{N}_{0}$ is the microscopic spacing between vehicle $i$ and its leader $i+1$. The corresponding microscopic density of vehicle \(i \in \mathbb{N}_{0}\) is given by $\rho_i$, which measures the fraction of the spacing occupied by the vehicle length. Notice that the admissibility condition requires that  $h_i \geq \Delta X$ for all $i \in \mathbb{N}_0$. Thus, we have
\[
0<\rho_i=\frac{\Delta X}{h_i}\leq 1, \quad \forall i \in \mathbb{N}_0.
\]
Furthermore, for each \(i\in\mathbb{N}_0\), \(\rho_i=1\) represents the limiting bumper-to-bumper configuration, in which the microscopic spacing between two consecutive vehicle positions equals the vehicle length, whereas \(\rho_i\approx 0\) corresponds to very large inter-vehicle microscopic spacing between vehicle \(i\) and its leader \(i+1\). Its reciprocal, \(\tau_i\), represents the microscopic specific volume associated with vehicle \(i\). Thus, larger values of \(\tau_i\) correspond to lower microscopic density and larger inter-vehicle microscopic spacing, while smaller values correspond to higher microscopic density and smaller inter-vehicle microscopic spacing. Finally, \(\bar{\tau}_i\) denotes the non-local perceived specific volume of vehicle \(i\). It is defined as a weighted average of the microscopic specific volume ahead of vehicle \(i\) and therefore captures the driver’s perception of downstream traffic conditions.

Next, we introduce the following discrete Lagrangian marker, or generalized velocity, associated with vehicle \(i \in \mathbb{N}_{0}\):
\begin{equation}
\label{eqn:w}
    w_i \coloneqq v_i + P(\bar{\tau_i}),
\end{equation}
where
\begin{equation}
\label{eqn:P}
P \colon \mathbb{R}_{>0} \to \mathbb{R}_{>0};\qquad \tau \mapsto \frac{\tau^{-\gamma}}{\gamma}
\end{equation}
denotes the specific volume traffic pressure function.

For every \(i\in\mathbb{N}_0\) and \(t\in\mathbb{R}_{\geq 0}\), observe that

\[
\dot{\tau}_i(t)
=
\frac{\dot{h}_i(t)}{\Delta X}
=
\frac{v_{i+1}(t)-v_i(t)}{\Delta X}.
\]
Combining this identity with \eqref{eq:micro_variables} and \eqref{eqn:w}, we obtain
\begin{align*}
\dot{w}_i(t)
&=
\dot{v}_i(t)
+
P'\bigl(\bar{\tau}_i(t)\bigr)\,\dot{\bar{\tau}}_i(t)=
\dot{v}_i(t) - \bar{\tau}_i(t)^{-\gamma-1}
\sum \limits_{k=i}^{\infty} \eta_{k-i}\,\dot{\tau}_k(t)\\
&=
\dot{v}_i(t) - (\Delta X)^\gamma\,
\frac{
\displaystyle\sum\limits_{k=i}^{\infty}
\eta_{k-i}\,\bigl(v_{k+1}(t)-v_k(t)\bigr)
}{
\displaystyle\Big(
\sum\limits_{k=i}^{\infty}\eta_{k-i}\,h_k(t)
\Big)^{\gamma+1}
} =0, \quad i \in \mathbb{N}_{0}, \quad t \in \mathbb{R}_{\geq 0}.
\end{align*}
Hence, the discrete Lagrangian marker \(w_i\) is conserved along the trajectory of vehicle \(i \in \mathbb{N}_{0}\).

As a result, the non-local microscopic ODE system \eqref{eq:ODEs} can be equivalently rewritten as the following discrete Lagrangian system:
\begin{equation}\label{eq:EODEs}
\begin{aligned}
\dot{\tau}_i(t)
&=
\frac{v_{i+1}(t)-v_i(t)}{\Delta X},
&& i\in\mathbb{N}_0, \quad t \in \mathbb{R}_{\geq 0},\\
\dot{w}_i(t)
&=0,
&& i\in\mathbb{N}_0, \quad t \in \mathbb{R}_{\geq 0},
\end{aligned}
\end{equation}
where the velocities are recovered from \cref{eqn:w} through
\[
v_i(t)=w_i(t)-P(\bar{\tau}_i(t)), \quad i\in\mathbb{N}_0, \quad t \in \mathbb{R}_{\geq 0}.
\]
The identity $\dot{w}_i(t)=0$ implies that
\begin{equation}
\label{eqn:w_cons}
w_i(t)\equiv w_i(0),
\qquad i\in\mathbb{N}_0, \quad t \in \mathbb{R}_{\geq 0}.
\end{equation}
The constant $w_i(0), i \in \mathbb{N}_{0}$ can be interpreted as the empty-road or maximum velocity of the $i$-th vehicle. Throughout the rest of the manuscript, we assume the equal-marker case corresponding to
\begin{equation}\label{eq:A3_equal_w}
w_i(0)=w^{*}
\quad
\text{for some } w^{*} \in \mathbb{R}_{>0} \text{ and for all } i\in\mathbb{N}_0.
\end{equation}
This assumption can be viewed as a uniform intrinsic driver property: all drivers have the same maximum velocity \(w^{*}\).

We now define a classical solution of the discrete Lagrangian
system \eqref{eq:EODEs} in the equal-marker case.

\begin{definition}[Classical Lagrangian solution]
\label{def:Lagrangian_solution}
Let the initial specific volumes satisfy
$\tau_i(0) \coloneqq \tau_{i,0}\in[1,\infty)$, with
\[
\bar{\tau}_{i,0}
\coloneqq
\sum_{k=0}^{\infty}\eta_k\,\tau_{i+k,0}<\infty
\quad \text{and} \quad
v_{i,0}\coloneqq w^*-P(\bar{\tau}_{i,0})\geq0,
\qquad i\in\mathbb{N}_0.
\]
A family $\{(\tau_i,w_i)\}_{i\in\mathbb{N}_0}$ satisfying
\[
\tau_i\in C^1([0,T]),
\qquad
w_i(t)\equiv w^*,
\qquad
\text{for every }i\in\mathbb{N}_0\text{ and }T \in \mathbb{R}_{>0},
\]
is called a classical Lagrangian solution of
\eqref{eq:EODEs} in the equal-marker case
\eqref{eq:A3_equal_w} if, for each $i\in\mathbb{N}_0$,
the series defining $\bar{\tau}_i$ in
\eqref{eq:micro_variables} converges uniformly on $[0,T]$
for every $T \in \mathbb{R}_{>0}$, with $\bar{\tau}_i(t)\geq1$
for all $t\in \mathbb{R}_{\geq 0}$, and
\[
\tau_i(t)
=
\tau_{i,0}
+\frac{1}{\Delta X}\int_0^t
\left[
P\bigl(\bar{\tau}_i(s)\bigr)
-P\bigl(\bar{\tau}_{i+1}(s)\bigr)
\right]\,\dd s
\qquad
\text{for all }t \in \mathbb{R}_{\geq 0}.
\]
The associated velocities are defined by
\[
v_i(t)\coloneqq w_i(t)-P(\bar{\tau}_i(t))
=w^*-P(\bar{\tau}_i(t)), \quad i \in \mathbb{N}_0.
\]
\end{definition}

\subsection{Well-posedness of the non-local microscopic dynamical systems}

In this subsection, we establish well-posedness of the non-local
microscopic dynamical system in its Lagrangian and Eulerian
formulations. We first prove global existence and uniqueness of solutions
for the Lagrangian system and show that it preserves a
collision-free property. We then reconstruct the vehicle
trajectories and establish well-posedness of the corresponding Eulerian system.

We begin by rewriting the first equation of the discrete Lagrangian system
\eqref{eq:EODEs} in vector form. Define the averaging operator
\(A \colon \ell^{\infty}(\mathbb{N}_0) \to \ell^{\infty}(\mathbb{N}_0); \tau \mapsto A[\tau]\) and the shift operator \(S \colon \ell^{\infty}(\mathbb{N}_0) \to \ell^{\infty}(\mathbb{N}_0); \tau \mapsto S[\tau]\) by
\[
(A[\tau])_i
\coloneqq \sum_{k=0}^{\infty}\eta_k\,\tau_{i+k}
=\bar{\tau}_i,
\qquad
(S[\tau])_i\coloneqq\tau_{i+1},
\qquad i\in\mathbb{N}_0.
\]
Both operators are bounded and linear. By the definitions of the two operators and the assumptions on the interaction weights in \cref{A1:eta_k}, we see that
\[
\|A[\tau]\|_\infty\leq\|\tau\|_\infty
\quad \text{and} \quad
\|S[\tau]\|_\infty\leq\|\tau\|_\infty.
\]
On the open set
\begin{equation}
\label{eqn_U}
U\coloneqq
\left\{\tau\in\ell^\infty(\mathbb{N}_0):
\inf_{i\in\mathbb{N}_0}\tau_i>0\right\},
\end{equation}
define the vector field
\[
F:U\to\ell^\infty(\mathbb{N}_0);\quad \tau \mapsto F[\tau],
\qquad
F[\tau]\coloneqq\frac{1}{\Delta X}\,(I-S)\,[P(A[\tau])],
\]
where $I$ denotes the identity operator and $P$, defined in \cref{eqn:P}, acts
componentwise. Under the equal-marker assumption \cref{eq:A3_equal_w},
the first equation in \eqref{eq:EODEs} reduces to
\begin{equation}
\label{eqn_vector_form}
\dot{\tau}(t)=F[\tau(t)],\qquad t \in \R_{\geq 0},
\qquad
\tau(0)=\tau_0,
\end{equation}
where $\tau(t)=(\tau_i(t))_{i\in\mathbb{N}_0}, t \in \mathbb{R}_{\geq 0}$ and
$\tau_0=(\tau_{i,0})_{i\in\mathbb{N}_0}$.
\begin{remark}
The discrete admissibility condition $\tau_{i,0} \in [1, \infty), i \in \mathbb{N}_0$,
together with $\tau_{i,0}\leq \tau_{\max}$ uniformly in $i$ for some \(\tau_{\max} \in \mathbb{R}_{\geq 1}\),
ensures that $\tau_0\in U$.
We emphasize that $F[\cdot]$ is defined on the larger open set $U$ to apply the
Picard--Lindel\"of theorem, including the case where some initial
specific volumes equal $1$. Preservation of the bounds $1\leq\tau_i(t)\leq \tau_{\max}, i \in \mathbb{N}_0, t\in \mathbb{R}_{\geq 0}$ is established subsequently.
\end{remark}

\begin{theorem}[Well-posedness of the Lagrangian system \eqref{eq:EODEs}]
\label{thm:Lagrangian_wellposedness}
Under the standing assumptions, suppose that
\[
\tau_{\min}\leq\tau_{i,0}\leq\tau_{\max},
\qquad
w_{i,0}=w^*,
\qquad
w^*-P(\bar{\tau}_{i,0})\geq0,
\qquad i\in\mathbb{N}_0,
\]
for constants $1\leq\tau_{\min}\leq\tau_{\max}<\infty$.
Then the discrete Lagrangian system \eqref{eq:EODEs}
admits a unique global classical Lagrangian solution
in the sense of \cref{def:Lagrangian_solution}.
Moreover,
\[
(\tau,w)\in
C^1\bigl(\mathbb{R}_{\geq 0};
\ell^\infty(\mathbb{N}_0)\times
\ell^\infty(\mathbb{N}_0)\bigr),
\]
and
\[
\tau_{\min}\leq\tau_i(t)\leq\tau_{\max},
\qquad
w_i(t)=w^*,
\qquad
i\in\mathbb{N}_0,\quad t \in \mathbb{R}_{\geq 0}.
\]
\end{theorem}

\begin{proof}

Since $\dot w_i=0$ and $w_{i,0}=w^*$, we have
$w_i(t)\equiv w^*$ for every $i\in\mathbb{N}_0$ and $t \in \mathbb{R}_{\geq 0}$. Thus, it suffices to establish the existence and uniqueness of solutions to the reduced system \eqref{eqn_vector_form} in $\tau$.
We first prove local well-posedness by verifying the
hypotheses of the Picard--Lindel\"of theorem in Banach spaces
\cite[p.~4]{Deimling1977}. To this end, we verify that
$F:U\to\ell^\infty(\mathbb{N}_0)$ is locally Lipschitz.

Fix $\tau^*\in U$ and set
$a=\frac12\inf\limits_{i\in\mathbb{N}_0}\tau_i^*>0$. For any $\tau \in B_{\ell^\infty}(\tau^*,a) \coloneqq \left\{\tau\in\ell^\infty(\mathbb{N}_0):
\|\tau-\tau^*\|_\infty<a\right\}$, we have
\[
\tau_i
\geq\tau_i^*-|\tau_i-\tau_i^*|
\geq 2\,a-\|\tau-\tau^*\|_\infty
>a, \quad i\in\mathbb{N}_0.
\]
In particular, $B_{\ell^\infty}(\tau^*,a)\subset U$.
For $\tau,\sigma\in B_{\ell^\infty}(\tau^*,a)$, nonnegativity and normalization of the weights imply
$(A[\tau])_i,(A[\sigma])_i\geq a,\, i \in \mathbb{N}_0$.
Since $|P'(s)|=s^{-\gamma-1} \leq a^{-\gamma-1}$ for \(s \geq a\), we deduce that
\[
\begin{aligned}
\|F[\tau]-F[\sigma]\|_\infty
&=\frac{1}{\Delta X}\,
\left\|(I-S)\left[(P(A[\tau])-P(A[\sigma])\right]\right\|_\infty\\
&\leq\frac{1}{\Delta X}\,
\left(
\|P(A[\tau])-P(A[\sigma])\|_\infty
+\|S[P(A[\tau])-P(A[\sigma])]\|_\infty
\right)\\
&\leq \frac{2}{\Delta X}\,
\|P(A[\tau])-P(A[\sigma])\|_\infty \leq\frac{2}{\Delta X\,a^{\gamma+1}}\,
\|A[\tau]-A[\sigma]\|_\infty\\
&\leq\frac{2}{\Delta X\,a^{\gamma+1}}\,
\|\tau-\sigma\|_\infty.
\end{aligned}
\]
Thus, $F$ is locally Lipschitz on $U$. The initial bounds $\tau_{\min}\leq\tau_{i,0}\leq \tau_{\max}$ ensure that
$\tau_0\in U$. The Picard--Lindel\"of theorem therefore yields
a unique maximal solution to the reduced system \eqref{eqn_vector_form} in \(\tau\),
\[
\tau\in C^1\bigl([0,T_{\max});\ell^\infty(\mathbb{N}_0)\bigr),
\qquad
\tau(t)\in U~~ \text{for $t \in [0,T_{\max})$},
\qquad
\tau(0)=\tau_0,
\]
for some $T_{\max}\in(0,\infty]$.

Next, we show that
$K\coloneqq
\{z\in\ell^\infty(\mathbb{N}_0):\tau_{\min}\leq z_i\leq \tau_{\max}
\text{ for every }i\in\mathbb{N}_0\}$
is invariant. We first verify that the vector field \(F\) points inward at the boundary of \(K\). Indeed, for $z\in K$, we have
\begin{align*}
(A[z])_i-(A[z])_{i+1} & = \sum\limits_{j=0}^{\infty} \eta_j\, z_{i+j} - \sum\limits_{j=0}^{\infty} \eta_j\, z_{i+1+j}=\eta_0\,z_i
-\sum_{j=1}^{\infty}(\eta_{j-1}-\eta_j)\,z_{i+j}
=\sum_{j=1}^{\infty}
(\eta_{j-1}-\eta_j)\,(z_i-z_{i+j}),
\end{align*}
where we used
$\sum_{j=1}^{\infty}(\eta_{j-1}-\eta_j)=\eta_0$ due to \cref{rem:eta}.
Since the weights \(\{\eta_k\}_{k \in \mathbb{N}_{0}}\) are nonincreasing,
\[
z_i=\tau_{\min}\implies (A[z])_i\leq(A[z])_{i+1},
\qquad
z_i=\tau_{\max}\implies (A[z])_i\geq(A[z])_{i+1}.
\]
As the pressure function $P$ is decreasing,
\[
(F[z])_i = \frac{1}{\Delta X}\,\left(P((A[z])_i) - (S[P(A[z])])_i\right) =  \frac{1}{\Delta X}\,\left(P((A[z])_i) - P((A[z])_{i+1})\right)
\]
satisfies
\begin{equation}
\label{inequalities_F}
z_i=\tau_{\min}\implies (F[z])_i \geq0,
\qquad
z_i=\tau_{\max}\implies (F[z])_i \leq0, \quad \forall i \in \mathbb{N}_{\geq 0}.
\end{equation}

We now use the above boundary inequalities to prove the invariance of $K$. Define the componentwise projection
$\Pi:\ell^\infty(\mathbb{N}_0)\to K; z \mapsto \Pi [z]$ by
\[
(\Pi [z])_i\coloneqq\min\{\tau_{\max},\max\{\tau_{\min},z_i\}\},
\qquad i\in\mathbb{N}_0.
\]
This map ensures that the entries of \(z \in \ell^{\infty}(\mathbb{N}_0)\) in $[\tau_{\min},\tau_{\max}]$ remain unchanged and replaces
each entry outside this interval by the nearest endpoint.
For the local solution $\tau \in C^1\bigl([0,T_{\max});\ell^\infty(\mathbb{N}_0)\bigr)$, define
\[
d(t)\coloneqq
\operatorname{dist}_{\ell^\infty}(\tau(t),K)
=\|\tau(t)-\Pi[\tau(t)]\|_\infty,
\qquad t\in[0,T_{\max}).
\]
Thus, $d(t)$ is continuous and measures the largest violation of the bounds
$\tau_{\min}\leq\tau_i(t)\leq \tau_{\max}, i \in \mathbb{N}_0$, and $d(t)=0$ if and only if
$\tau(t)\in K$.

Fix $T\in(0,T_{\max})$ and define
\[
m(t)\coloneqq\inf_{i\in\mathbb{N}_0}\tau_i(t) \quad \text{for $t \in [0,T]$.}
\]
Since $\tau(t)\in U$, we have $m(t)>0$. Moreover, as
\[
|m(t)-m(s)|\leq\|\tau(t)-\tau(s)\|_\infty,
\]
the continuity of $\tau$ in $\ell^\infty$ implies the continuity
of $m$. Thus, $m(t)$ admits a strictly positive minimum within
the compact interval $[0,T]$. Set
\[
b_T\coloneqq\min\left\{\tau_{\min},\min_{t\in[0,T]}m(t)\right\}>0.
\]
Then $\tau_i(t)\geq b_T$ for every $i \in \mathbb{N}_0$ and $t\in[0,T]$.
By definition,
$(\Pi[\tau(t)])_i\geq\tau_{\min}\geq b_T$ as well.
The preceding local Lipschitz estimate for \(F\) therefore gives
\[
\|F[\tau(t)]-F[\Pi[\tau(t)]]\|_\infty
\leq L_T\,d(t),
\qquad
L_T\coloneqq\frac{2^{\gamma+2}}{\Delta X\,b_T^{\gamma+1}},
\qquad t\in[0,T].
\]
If $\tau_i(t)<\tau_{\min}$, then $(\Pi[\tau(t)])_i=\tau_{\min}$, so the first
lower boundary inequality in \eqref{inequalities_F} gives $(F[\Pi[\tau(t)]])_i \geq 0$.
Consequently,
\[
-\dot\tau_i(t) = -(F[\tau(t)])_i
\leq (F[\Pi[\tau(t)]])_i -(F[\tau(t)])_i
\leq L_T\,d(t).
\]
Similarly, by the second inequality in \eqref{inequalities_F}, if $\tau_i(t)>\tau_{\max}$, then
$(F[\Pi[\tau(t)]])_i \leq 0$, whence
\[
\dot\tau_i(t) = (F[\tau(t)])_i
\leq (F[\tau(t)])_i - (F[\Pi[\tau(t)]])_i
\leq L_T\,d(t).
\]
Consequently, the chain rule allows us to obtain
\[
\begin{aligned}
\frac{\dd}{\dd t}(\tau_{\min}-\tau_i(t))_+
&=-\dot{\tau}_i(t)\,
\mathbf{1}_{\{\tau_i(t)<\tau_{\min}\}}
\leq L_T\,d(t),\\
\frac{\dd}{\dd t}(\tau_i(t)-\tau_{\max})_+
&=\dot{\tau}_i(t)\,
\mathbf{1}_{\{\tau_i(t)>\tau_{\max}\}}
\leq L_T\,d(t),
\end{aligned}
\]
for each $i\in\mathbb{N}_0$ and almost every $t\in[0,T]$,
where $r_+\coloneqq\max\{r,0\}$ and $\mathbf{1}_E$
represents the indicator function of the set $E$. Integrating the preceding differential inequalities and
using $\tau_0\in K$, so that both initial positive parts
vanish, we obtain
\[
\begin{aligned}
(\tau_{\min}-\tau_i(t))_+
&\leq (\tau_{\min}-\tau_i(0))_+
+L_T\int_0^t d(s)\,\dd s
=L_T\int_0^t d(s)\,\dd s,\\
(\tau_i(t)-\tau_{\max})_+
&\leq (\tau_i(0)-\tau_{\max})_+
+L_T\int_0^t d(s)\,\dd s
=L_T\int_0^t d(s)\,\dd s.
\end{aligned}
\]
Since the right-hand side is independent of $i$, taking
the maximum of the two positive parts and then taking the
supremum over $i$, we deduce that
\begin{align*}
d(t)
=\|\tau(t)-\Pi[\tau(t)]\|_\infty =\sup_{i\in\mathbb{N}_0}
|\tau_i(t)-(\Pi[\tau(t)])_i| &=\sup_{i\in\mathbb{N}_0}
\max\left\{(\tau_{\min}-\tau_i(t))_+,\,(\tau_i(t)-\tau_{\max})_+\right\} \\
&\leq L_T\int_0^t d(s)\,\dd s.
\end{align*}
As $d(0) = 0$, Gronwall's inequality implies that $d(t)=0$ for all $t \in [0,T]$. Since $T<T_{\max}$ is arbitrary, we conclude that
\[
\tau_{\min}\leq\tau_i(t)\leq \tau_{\max}
\qquad
\text{for all }i\in\mathbb{N}_0
\text{ and }t\in[0,T_{\max}).
\]

It remains to show that $T_{\max}=\infty$.
The preserved bounds, together with nonnegativity and
normalization of the weights, imply
$\tau_{\min}\leq\bar\tau_i(t)\leq\tau_{\max}$.
Since $P$ is decreasing, we obtain
\[
\|\dot\tau(t)\|_\infty
\leq\frac{P(\tau_{\min})-P(\tau_{\max})}{\Delta X}
\eqqcolon B.
\]
Consequently,
\[
\|\tau(t)-\tau(s)\|_\infty\leq B\,|t-s|,
\qquad 0\leq s,t<T_{\max}.
\]
We argue by contradiction and assume that $T_{\max}<\infty$.
The preceding estimate shows that $\tau(t)$ is Cauchy
in $\ell^\infty$ as $t\uparrow T_{\max}$.
Completeness of $\ell^\infty$ and closedness of $K$
therefore yield a limit $\tau^*\in K\subset U$. Consequently, the
local existence result with initial value $\tau^*$, together
with the continuity of $F$, provides a $C^1$ extension of the local solution
beyond time $T_{\max}$, contradicting the maximality of $T_{\max}$. In conclusion, $T_{\max}=\infty$, and the desired uniqueness result follows from the local uniqueness.
\end{proof}

\begin{figure}[htbp]
    \centering
    \includegraphics[width=0.6\linewidth]{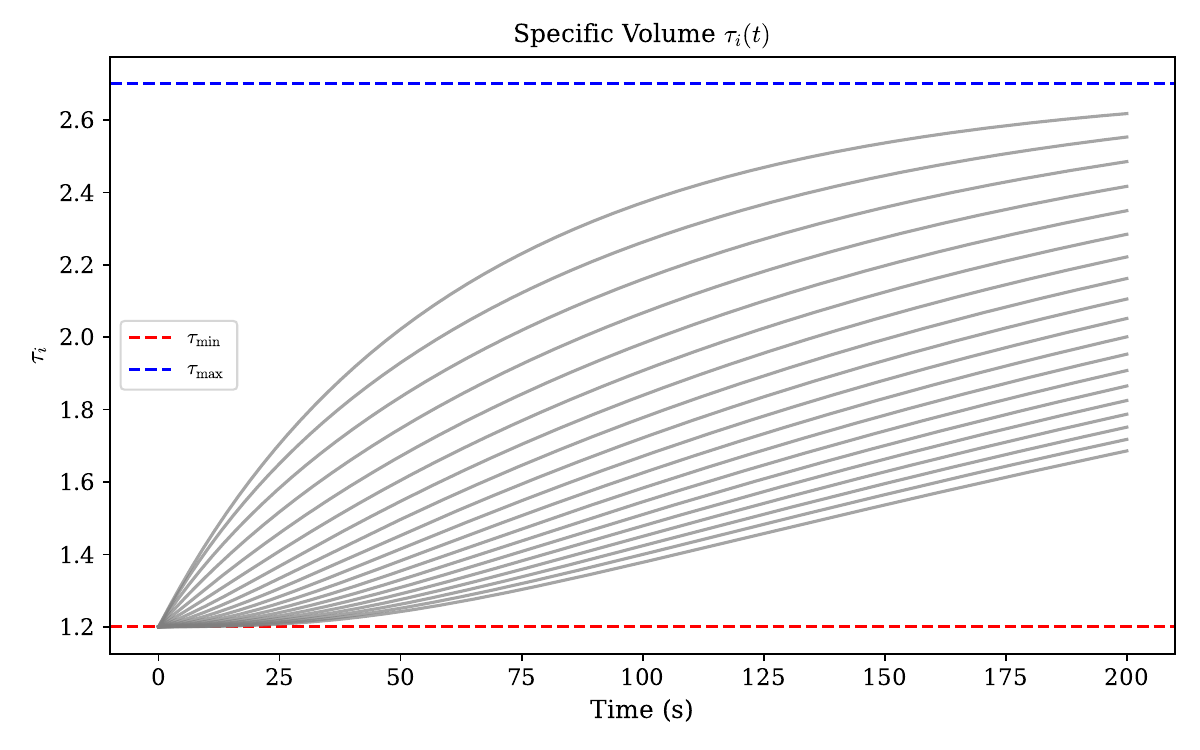}
    \caption{Time evolution of the specific volumes
    $\tau_i(t)$, with lower and upper bounds
    $\tau_{\min}=1.2$ and $\tau_{\max}=2.7$.}
    \label{fig:tautime}
\end{figure}

We employ a fourth-order Runge--Kutta (RK4) scheme with time
step $\Delta t=0.01$ and the parameters listed in
Table~\ref{tab:odeparams} to simulate the discrete Lagrangian
system \eqref{eq:EODEs} and illustrate the bounds established in
\cref{thm:Lagrangian_wellposedness}.
We simulate $N$ vehicles on a single lane. To prescribe the downstream boundary data, we append
$N-1$ ghost vehicles beyond the leading physical vehicle
and fix their specific volumes at
$\tau_{\mathrm{ghost}}=\tau_{\max}$.
This imposes a constant downstream state and ensures that each real vehicle sees at least $N-1$ leaders ahead of them. The initial specific volumes of the real vehicles are taken to be $\tau_i(0)=\tau_{\min}$.
Figure~\ref{fig:tautime} shows the evolution of the specific
volumes relative to the bounds $\tau_{\min}$ and $\tau_{\max}$.

\begin{table}[htbp]
    \centering
    \begin{tabular}{clc}
        \hline
        Parameter & Description & Value \\
        \hline
        $N$ & Number of vehicles & $20$ \\
        $\gamma$ & Exponent of the pressure $P$ & $1$ \\
        $\eta(s)$ & Interaction weights & $\frac{1}{2}\,\expo^{-s/2}$ \\
        $\tau_{\min}$ & Lower bound on specific volume & $1.2$ \\
        $\tau_{\max}$ & Upper bound on specific volume & $2.7$ \\
        $w^*$ & Empty road velocity & $1.0$ \\
        \hline
    \end{tabular}
    \caption{Parameters used in the numerical simulation of the discrete Lagrangian system with finitely many vehicles.}
    \label{tab:odeparams}
\end{table}

We now use the Lagrangian solution to construct a global classical Eulerian solution of \eqref{eq:ODEs}.
The velocities are recovered from the conserved markers, and the positions are obtained by time integration.
We verify that the reconstructed trajectories satisfy
the prescribed initial conditions, preserve the spacing
relation, and solve the original microscopic ODE systems.

\begin{theorem}[Global existence of classical Eulerian solutions]
\label{thm:Eulerian_existence}
Under the standing assumptions, suppose that the initial
data satisfy
\[
\tau_{\min}\,\Delta X
\leq x_{i+1,0}-x_{i,0}
\leq \tau_{\max}\Delta X,
\qquad
v_{i,0}\geq0,
\qquad i\in\mathbb{N}_0,
\]
for some constants $1\leq\tau_{\min}\leq\tau_{\max}<\infty$.
Define
\[
\tau_{i,0}\coloneqq
\frac{x_{i+1,0}-x_{i,0}}{\Delta X},
\qquad
\bar\tau_{i,0}\coloneqq
\sum_{k=0}^{\infty}\eta_k\,\tau_{i+k,0},
\]
and assume the equal-marker condition \eqref{eq:A3_equal_w},
namely,
\[
w_{i,0}\coloneqq v_{i,0}+P(\bar\tau_{i,0})=w^*,
\qquad i\in\mathbb{N}_0,
\]
for some constant $w^*  \in \mathbb{R}_{>0}$.
Then the microscopic system \eqref{eq:ODEs} admits a
global classical Eulerian solution in the sense of
\cref{def:sol} with the prescribed initial data.
\end{theorem}
\begin{proof}
The initial spacing bounds, nonnegative initial velocities,
and equal-marker condition ensure that
\cref{thm:Lagrangian_wellposedness} applies, hence there exists a unique global solution of the discrete Lagrangian system with
\[
\tau\in C^1\bigl(\mathbb{R}_{\geq 0};\ell^\infty(\mathbb{N}_0)\bigr),
\qquad
\tau_{\min}\leq\tau_i(t)\leq\tau_{\max},
\qquad
w_i(t)\equiv w^*.
\]
Define
\[
v_i(t)\coloneqq w^*-P(\bar\tau_i(t)),
\qquad
x_i(t)\coloneqq x_{i,0}+\int_0^t v_i(s)\,\dd s,
\qquad i\in\mathbb{N}_0,\quad t\geq0.
\]
The equal-marker condition ensures that
$v_i(0)=w^*-P(\bar\tau_{i,0})=v_{i,0}$, and
$x_i(0)=x_{i,0}$ follows directly from the construction.
Boundedness and linearity of the averaging operator $A$,
positivity of $\bar{\tau}_i$, and the smoothness of $P$ imply that
$v_i\in C^1([0,T])$ and $x_i\in C^2([0,T])$
for every $T>0$.
Integrating the first equation of \eqref{eq:EODEs} yields
\[
x_{i+1}(t)-x_i(t)
=\tau_{i,0}\,\Delta X
+\int_0^t(v_{i+1}(s)-v_i(s))\,\dd s
=\tau_i(t)\,\Delta X.
\]

The preserved bounds and normalization of the weights imply
$\tau_{\min}\leq\bar\tau_k(t)\leq\tau_{\max}$.
Consequently,
\[
|x_{k+1}(t)-x_k(t)|\leq\Delta X\,\tau_{\max},
\qquad
|v_{k+1}(t)-v_k(t)|
\leq P(\tau_{\min})-P(\tau_{\max}),
\]
uniformly in $k$ and $t$.
The Weierstrass $M$-test and summability of the weights
therefore give absolute and uniform convergence of the
series defining $H_i$ and $G_i$ on every $[0,T]$.
Furthermore,
\[
H_i(t)=\bar\tau_i(t)\,\Delta X
\geq \tau_{\min}\,\Delta X >0, \quad i \in \mathbb{N}_0.
\]

Since $A$ is bounded and linear,
$\dot{\bar\tau}_i=(A[\dot\tau])_i=G_i/\Delta X$ for $i \in \mathbb{N}_0$.
Using $P'(s)=-s^{-\gamma-1}$ for $s > 0$, $H_i=\bar\tau_i\,\Delta X$, and
$C_\gamma=(\Delta X)^\gamma$, we obtain
\[\dot v_i
=-P'(\bar\tau_i)\,\dot{\bar\tau}_i
=\frac{\bar\tau_i^{-\gamma-1}\,G_i}{\Delta X}
=C_\gamma\,\frac{G_i}{H_i^{\gamma+1}}.
\]
Upon integration, we deduce that
\[v_i(t)=v_{i,0}
+C_\gamma\int_0^t
\frac{G_i(s)}{(H_i(s))^{\gamma+1}}\,\dd s.\]
Together with the defining integral identity for $x_i(t)$, this verifies \cref{def:sol} and completes the construction
of a global classical Eulerian solution.
\end{proof}

The preserved bounds on the specific volumes imply
uniform upper and lower bounds on the spacings between
consecutive vehicles. These bounds ensure non-overlap and, when $\tau_{\min}>1$, a uniformly positive clearance between vehicles, as detailed below.

\begin{remark}[Spacing bounds and collision avoidance]
For the solution constructed in \cref{thm:Eulerian_existence},
the preserved bounds on the specific volumes yield
\[
\tau_{\min}\,\Delta X
\leq x_{i+1}(t)-x_i(t)
=\tau_i(t)\,\Delta X
\leq \tau_{\max}\,\Delta X,
\qquad i\in\mathbb{N}_0,\quad t\geq0.
\]
Thus, the spacings between consecutive vehicles are
uniformly bounded from above and below. In particular,
\[
(\tau_{\min}-1)\,\Delta X
\leq x_{i+1}(t)-x_i(t)-\Delta X
\leq (\tau_{\max}-1)\,\Delta X.
\]
Under the assumption that $\tau_{\min}>1$, consecutive vehicles remain separated
by a uniformly positive clearance, ensuring that no collision between consecutive vehicles can occur at any positive time. If $\tau_{\min}=1$, these bounds guarantee non-overlap but do not exclude bumper-to-bumper contact.
\end{remark}

The bounds on the specific volumes also yield uniform
bounds on the associated velocities.

\begin{lemma}[Uniform velocity bounds]
\label{lem:velocity_bounds}
For the solution constructed in \cref{thm:Eulerian_existence},
suppose additionally that $w^*\geq P(\tau_{\min})$.
Then
\begin{equation}\label{eq:unif_bound_v}
0\leq w^*-P(\tau_{\min})
\leq v_i(t)
\leq w^*-P(\tau_{\max})<w^*,
\qquad i\in\mathbb{N}_0,\quad t\geq0.
\end{equation}
\end{lemma}

\begin{proof}
The bounds in \cref{thm:Lagrangian_wellposedness},
together with nonnegativity and normalization of the weights,
give
\[
\tau_{\min}\leq\bar\tau_i(t)\leq\tau_{\max}.
\]
Since $v_i(t)=w^*-P(\bar\tau_i(t))$ and the pressure function $P$ is positive and decreasing,
\[w^*-P(\tau_{\min})
\leq v_i(t)\leq w^*-P(\tau_{\max})<w^*.\]
The lower bound is nonnegative due to the assumption.
\end{proof}

\begin{figure}[htbp]
  \centering
  \subcaptionbox*{}[0.48\textwidth]{
    \includegraphics[width=\linewidth]{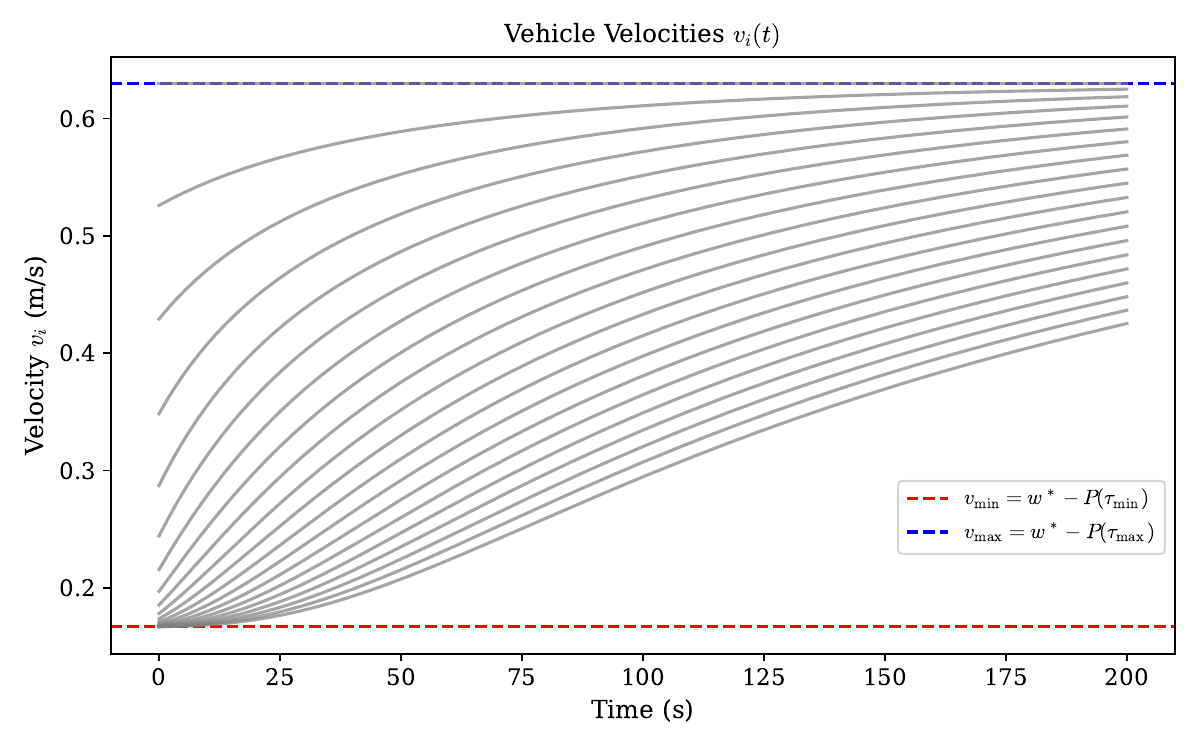}
  }
  \hfill
  \subcaptionbox*{}[0.48\textwidth]{
    \includegraphics[width=\linewidth]{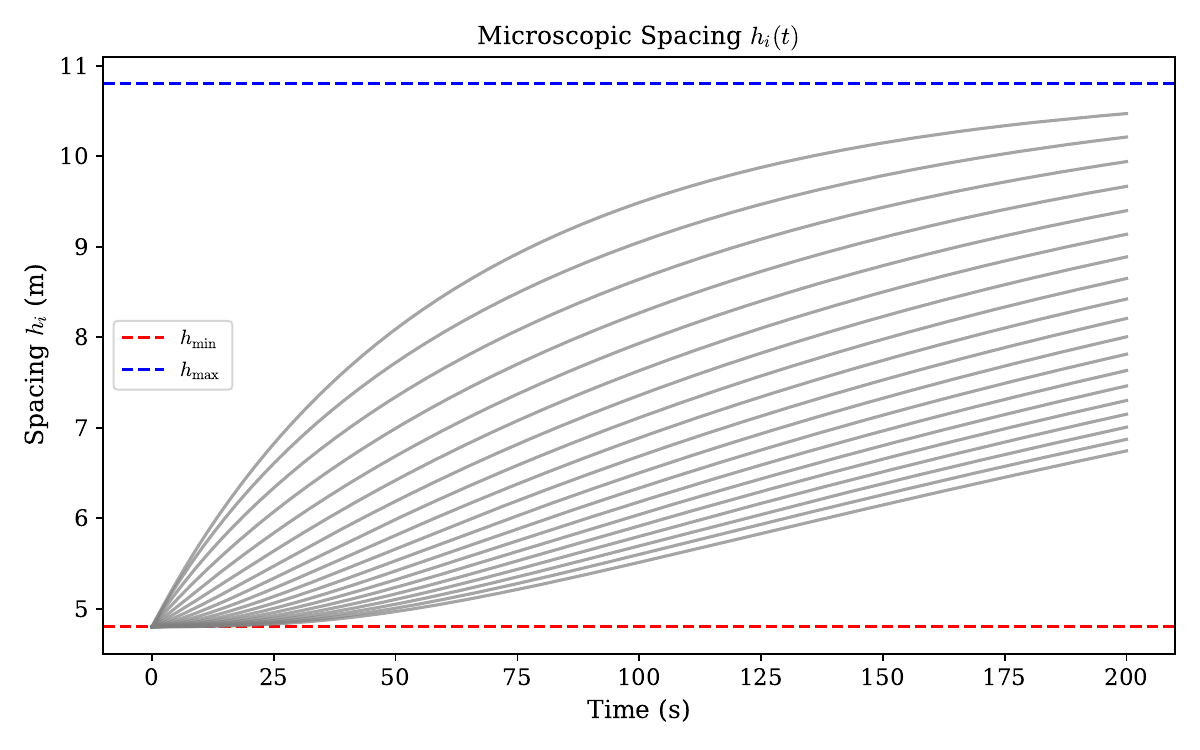}
  }
  \caption{Time evolution of the velocities $v_i(t)$ and microscopic spacings $h_i(t)$ with lower and upper bounds.}
  \label{fig:micro_vi_hi}
\end{figure}

Using the same experimental set-up as in Figure \ref{fig:tautime}, we demonstrate the velocity bounds in  \cref{lem:velocity_bounds}. The initial vehicle velocities $v_i(0)$ are determined by the initial specific volumes $\tau_i(0)$ using the relation

\begin{equation*}
    v_i(0) = w^* - P(\bar{\tau}_i(0)) = w^* - \frac{1}{\gamma} \left( \sum_{k=i}^{\infty} \eta_{k-i}\, \tau_k(0) \right)^{-\gamma}.
\end{equation*}
Figure~\ref{fig:micro_vi_hi} displays the velocity and microscopic spacing bounds.

\begin{remark}[Uniqueness of Eulerian solutions]
Under the settings of \cref{thm:Eulerian_existence},
uniqueness of the Eulerian solution follows from
Lagrangian uniqueness within the class of classical
Eulerian solutions whose normalized spacings are
uniformly bounded from above and away from zero on every
finite time interval.
Indeed, any such Eulerian solution induces a Lagrangian solution
through
\[
\tau_i=\frac{x_{i+1}-x_i}{\Delta X},
\qquad
w_i=v_i+P(\bar\tau_i)\equiv w^*.
\]
Lagrangian uniqueness determines $\tau$ uniquely,
and hence the reconstruction formulas
\[
v_i(t)=w^*-P(\bar\tau_i(t)),
\qquad
x_i(t)=x_{i,0}+\int_0^t v_i(s)\,\dd s
\]
uniquely determine the velocities and positions in the Eulerian system \eqref{eq:ODEs}.
\end{remark}

\section{The many-particle limit of the non-local microscopic model}
\label{sec_macro_lim}
\subsection{Formal derivation of the many-particle limit of the microscopic model}
\subsubsection{Formal derivation of a system of non-local Lagrangian PDEs}

In this subsection, we formally derive the many-particle limit
of the non-local microscopic Lagrangian system \eqref{eq:EODEs}
as the common vehicle length \(\Delta X \to 0\).

We assign each vehicle \(i\in\mathbb{N}_0\) the fixed Lagrangian
label \(X_i\coloneqq i\,\Delta X\). These labels form a uniform grid
on \(\mathbb{R}_{\geq0}\), with spacing \(\Delta X\), and remain
unchanged as the vehicles move. As \(\Delta X\to0\), the grid
becomes increasingly fine, motivating a continuum description
in terms of a continuous Lagrangian coordinate
\(X\in\mathbb{R}_{\geq0}\). We assume that the discrete vehicle
trajectories can be approximated by a sufficiently smooth Lagrangian-to-Eulerian map \(x\colon \mathbb{R}_{\geq 0}^2 \to \mathbb{R}; (t,X) \mapsto x(t, X)\), whose values at the vehicle labels satisfy
\[
x_i(t)\approx x(t,X_i), \qquad i \in \mathbb{N}_0,\,\quad t \in \mathbb{R}_{\geq 0}.
\]
Define the corresponding continuum velocity by
\begin{equation}
\label{eqn_v_x}
v(t,X)\coloneqq\partial_t x(t,X), \qquad (t, X) \in \mathbb{R}_{\geq 0}^2.
\end{equation}
Since the vehicle labels \(X_i\) are fixed in time, we formally obtain
\[
v_i(t)=\dot{x}_i(t)
\approx\partial_t x(t,X_i)=v(t,X_i).
\]
Define the continuum specific volume by
\[
\tau(t,X)\coloneqq\partial_Xx(t,X),
\qquad (t,X)\in\mathbb{R}_{\geq0}^2.
\]

Throughout the formal derivation, we assume that the continuum
specific volume satisfies the uniform lower bound
\begin{align}
\label{ass_tau_min}
\tau(t,X)\geq\tau_{\min} \geq 1,
\qquad (t,X)\in\mathbb{R}_{\geq0}^2.
\end{align}

\begin{remark}
\label{rem:x_X_infty}
Since \(\partial_Xx=\tau\), assumption \eqref{ass_tau_min} implies
\[
x(t,X)
=x(t,0)+\int_0^X\tau(t,S)\,\dd S
\geq x(t,0)+\tau_{\min}\,X, \quad (t, X) \in \mathbb{R}_{\geq 0}^2.
\]
Thus, for each fixed \(t \in \mathbb{R}_{\geq 0}\), the Lagrangian-to-Eulerian map is strictly
increasing and tends to infinity as \(X\to\infty\).
\end{remark}

To relate this quantity to the microscopic specific volume,
we use \(X_{i+1}=X_i+\Delta X\) and \cref{eq:micro_variables}.
Under the assumed smooth approximation,
\begin{align*}
\tau_i(t)  =\frac{x_{i+1}(t)-x_i(t)}{\Delta X} &\approx \frac{x(t,X_i+\Delta X)-x(t,X_i)}{\Delta X}\\ \intertext{Taylor expansion of the function \(x(t,X)\) at \(X_i\) yields }
& = \frac{x(t,X_i)+\Delta X\,\partial_X x(t,X_i) +\mathcal{O}((\Delta X)^2)-x(t,X_i)}{\Delta X} \\
& = \partial_Xx(t,X_i) + \mathcal{O}(\Delta X).
\end{align*}
Thus, \(\tau_i(t)\approx\tau(t,X_i)\) as \(\Delta X\to0\).

Furthermore, the discrete relation $\dot{\tau}_i(t) = \frac{v_{i+1} - v_i(t)}{\Delta X}$ can be approximated by the following:
\begin{equation}\label{eq:specific_volume_relation}
\partial_t \tau(t,X_i) \approx \frac{v(t,X_i+\Delta X) - v(t,X_i)}{\Delta X} \approx \partial_X v(t,X_i) + \mathcal{O}(\Delta X).
\end{equation}
Taking the limit as $\Delta X \to 0$ in \eqref{eq:specific_volume_relation} leads us to
\begin{equation}\label{eq:specific_volume}
\partial_t \tau(t,X) = \partial_X v(t,X).
\end{equation}

We now define the continuum Lagrangian marker by
\[
w(t,X)\coloneqq v(t,X)+P(\bar{\tau}(t,X)),
\qquad (t,X)\in\mathbb{R}_{\geq0}^2,
\]
where
\[
\bar{\tau}(t,X)
\coloneqq\int_0^\infty\eta(s)\,\tau(t,X+s)\,\dd s
\]
is the non-local average of the continuum specific volume with \(\eta\) satisfying \cref{A1:eta_k}.
To relate this definition to the discrete Lagrangian markers,
we use \cref{A1:eta_k}, \cref{eq:micro_variables} and the assumed smooth approximation:
\begin{align*}
\bar{\tau}_i(t)
=\sum_{k=0}^{\infty}\eta_k\,\tau_{i+k}(t)
&\approx
\sum_{k=0}^{\infty}
\int_{k\Delta X}^{(k+1)\Delta X}
\eta(s)\,\tau(t,X_i+k\Delta X)\,\dd s\\
&\approx
\int_0^\infty\eta(s)\,\tau(t,X_i+s)\,\dd s
=\bar{\tau}(t,X_i).
\end{align*}
Thus, assuming convergence of the weighted sums and positivity
of the limiting non-local specific volume, we formally obtain
\[
w_i(t)
=v_i(t)+P(\bar{\tau}_i(t))
\approx v(t,X_i)+P(\bar{\tau}(t,X_i))
=w(t,X_i).
\]
Since the discrete Lagrangian markers satisfy
\(\dot{w}_i(t)=0\), we have
\[
w_i(t)=w_i(0)
\qquad\text{for every }i\in\mathbb{N}_0\text{ and }t\geq0.
\]
Passing formally to the continuum limit at a fixed Lagrangian
coordinate \(X\), we obtain
\[
w(t,X)=w(0,X) \qquad\text{for all $t\geq 0$.}
\]
Thus, the continuum Lagrangian marker is independent of time
at each fixed label \(X\), and consequently,
\begin{equation}\label{eq:invariance_of_Lagrangian_marker}
\partial_t w(t,X)=0.
\end{equation}

Combining the preceding formal limits, we obtain the following non-local
macroscopic system in Lagrangian coordinates:
\begin{equation}\label{eq:LPDE}
\begin{aligned}
\partial_t\tau(t,X)&=\partial_Xv(t,X), && (t,X)\in\mathbb{R}_{\geq 0}^2\\
\partial_tw(t,X)&=0, && (t,X)\in\mathbb{R}_{\geq 0}^2
\end{aligned}
\end{equation}
where the velocity is determined by
\begin{equation}\label{eq:marker_Lagrange}
v(t,X)=w(t,X)-P(\bar{\tau}(t,X)),
\qquad
\bar{\tau}(t,X)
=\int_0^\infty\eta(s)\,\tau(t,X+s)\,\dd s.
\end{equation}

\begin{definition}[Weak Lagrangian solution in the equal-marker case]
\label{def:weak_solution_Lagrangian}
Let $\tau^{\mathrm{in}}\in L^\infty(\mathbb{R}_{>0})$ satisfy
\[
1\leq\tau_{\min}\leq\tau^{\mathrm{in}}(X)
\leq\tau_{\max}<\infty
\quad\text{for almost every }X \in \mathbb{R}_{>0},
\]
and fix $w^*\geq P(\tau_{\min})$.
A pair $(\tau,w)$, with $w(t,X)\equiv w^*, (t, X) \in \mathbb{R}_{\geq 0}^2$, is called
a weak Lagrangian solution of
\eqref{eq:LPDE}--\eqref{eq:marker_Lagrange}
with initial data $(\tau^{\mathrm{in}},w^*)$ if
\[
\tau\in
C\bigl(\mathbb{R}_{\geq 0};L^1_{\mathrm{loc}}(\mathbb{R}_{\geq 0})\bigr),
\]
and, for every $t \in \mathbb{R}_{\geq 0}$,
\[
\tau_{\min}\leq\tau(t,X)\leq\tau_{\max}
\quad\text{for almost every }X \in \mathbb{R}_{>0},
\]
with
\[
\tau(0,\cdot)=\tau^{\mathrm{in}}
\quad\text{in }L^1_{\mathrm{loc}}(\mathbb{R}_{\geq 0}).
\]
The associated velocity is defined by
\[
v(t,X)\coloneqq w^*-P\bigl(\bar\tau(t,X)\bigr),
\qquad
\bar\tau(t,X)\coloneqq
\int_0^\infty\eta(s)\,\tau(t,X+s)\,\dd s,
\]
for almost every $(t,X)\in\mathbb{R}_{>0}^2$.
Moreover, for every test function
$\varphi\in C_c^1(\mathbb{R}_{\geq 0}\times\mathbb{R}_{>0})$, it holds that
\[
\int_0^\infty\int_0^\infty
\left(
\tau(t,X)\,\partial_t\varphi(t,X)
-v(t,X)\,\partial_X\varphi(t,X)
\right)\,\dd X\,\dd t
+
\int_0^\infty
\tau^{\mathrm{in}}(X)\,\varphi(0,X)\,\dd X
=0.
\]
\end{definition}

\subsubsection{Formal derivation of a system of non-local Eulerian PDEs}\label{sec:3.1.2}

In this subsection, we formally express the Lagrangian PDE system
\eqref{eq:LPDE} in Eulerian coordinates \((t,y)\), where \(t\in \mathbb{R}_{\geq 0}\)
denotes time and \(y\in\mathbb{R}\) denotes physical road position.
The two coordinate systems are related by
\[
y=x(t,X),
\qquad (t,X)\in\mathbb{R}_{\geq0}^2,
\]
where \(x(t,X)\) gives the physical position of the vehicle at time \(t\) associated with
the Lagrangian marker \(X\). Assume that the Lagrangian-to-Eulerian map is
sufficiently smooth and satisfies
\[
\partial_Xx(t,X)=\tau(t,X) >0 ,
\qquad (t,X)\in\mathbb{R}_{\geq0}^2.
\]
For each fixed \(t \in \mathbb{R}_{\geq 0}\), the map \(X\mapsto x(t,X)\) is therefore
strictly increasing and invertible on its image
\(I_t\coloneqq x(t,\mathbb{R}_{\geq 0})\). Denote its inverse by \(\mathcal{X} \colon \mathbb{R}_{\geq 0} \times I_t \to \mathbb{R}; (t, y) \mapsto X\). The inverse map \(\mathcal{X}(t,y)\), also known as the Eulerian-to-Lagrangian map,
identifies the Lagrangian marker located at a given road position \(y\) at time \(t\). By definition, we have
\begin{equation}
\label{eqn:x_X_fancy}
\mathcal{X}(t,x(t,X))=X
\quad\text{for } (t, X) \in \mathbb{R}_{\geq 0}^2,
\qquad
x(t,\mathcal{X}(t,y))=y
\quad\text{for } (t, y)\in \mathbb{R}_{\geq 0} \times I_t.
\end{equation}

Using the inverse map \(\mathcal{X}\), we define the
Eulerian density, velocity, and marker, respectively, by
\[
\rho(t,y)\coloneqq\frac{1}{\tau(t,\mathcal{X}(t,y))},
\qquad
u(t,y)\coloneqq v(t,\mathcal{X}(t,y)),
\qquad
W(t,y)\coloneqq w(t,\mathcal{X}(t,y)),
\]
for \(t\in \mathbb{R}_{\geq 0}\) and \(y\in I_t\). Equivalently,
\begin{equation}
\label{eqn:rho_tau_u_v_W_w}
\rho(t,x(t,X))=\frac{1}{\tau(t,X)},
\qquad
u(t,x(t,X))=v(t,X),
\qquad
W(t,x(t,X))=w(t,X), \quad (t, X) \in \mathbb{R}_{\geq 0}^2.
\end{equation}

\begin{remark}
Differentiating the second identity in \eqref{eqn:x_X_fancy}
with respect to \(y\) and applying the chain rule yields
\[
(\partial_Xx)(t,\mathcal{X}(t,y))\,
\partial_y\mathcal{X}(t,y)=1.
\]
Since \(\partial_Xx=\tau\), we obtain
\begin{equation}
\label{eqn_X_y_rho}
\partial_y\mathcal{X}(t,y)
=\frac{1}{\tau(t,\mathcal{X}(t,y))}
=\rho(t,y),
\quad y\in I_t, \quad t\geq0.
\end{equation}
Thus, the Eulerian density \(\rho\) is the spatial partial derivative of
the Eulerian-to-Lagrangian map \(\mathcal{X}\).
\end{remark}

Using the first identity in \eqref{eqn:rho_tau_u_v_W_w} and
applying the chain rule at fixed \(X \in \mathbb{R}_{\geq0}\), we obtain
\begin{align*}
\partial_t\tau(t,X)
=\partial_t\left(\frac{1}{\rho(t,x(t,X))}\right)
&=-\frac{
(\partial_t\rho)(t,x(t,X))
+(\partial_y\rho)(t,x(t,X))\,\partial_tx(t,X)
}{\rho^2(t,x(t,X))}\\
&=-\frac{
(\partial_t\rho)(t,x(t,X))
+u(t,x(t,X))\,(\partial_y\rho)(t,x(t,X))
}{\rho^2(t,x(t,X))},
\end{align*}
where in the last equality, we used
\(\partial_tx(t,X)=v(t,X)=u(t,x(t,X))\).

Similarly, using \(v(t,X)=u(t,x(t,X))\), the chain rule gives
\begin{equation*}
\partial_X v(t,X)
=(\partial_yu)(t,x(t,X))\,\partial_Xx(t,X)
=(\partial_yu)(t,x(t,X))\,\tau(t,X)
=\frac{(\partial_yu)(t,x(t,X))}
{\rho(t,x(t,X))},
\end{equation*}
where we used \(\partial_Xx(t,X)=\tau(t,X)\) and
\(\tau(t,X)=1/\rho(t,x(t,X))\).

Consequently, the first equation in \eqref{eq:LPDE} implies that

\[
-\frac{\partial_t\rho(t,y)+u(t,y)\,\partial_y\rho(t,y)}
{\rho^2(t,y)}
=
\frac{\partial_y u(t,y)}{\rho(t,y)},
\qquad y=x(t,X).
\]
Multiplying both sides by \(\rho^2(t,y)\) in the above equality and rearranging yields
\[
\partial_t\rho(t,y)
+u(t,y)\,\partial_y\rho(t,y)
+\rho(t,y)\,\partial_yu(t,y)=0.
\]
By the product rule, this is precisely the
conservation of mass property expressed in the Eulerian coordinates:
\[
\partial_t\rho(t,y)
+\partial_y\bigl(\rho(t,y)\,u(t,y)\bigr)=0.
\]

Using \(w(t,X)=W(t,x(t,X))\) and the second equation in \eqref{eq:LPDE} , the chain rule gives
\begin{align*}
0=\partial_tw(t,X)
&=(\partial_tW)(t,x(t,X))
+(\partial_yW)(t,x(t,X))\,\partial_tx(t,X)
\intertext{by \cref{eqn_v_x} and \cref{eqn:rho_tau_u_v_W_w} }
&=(\partial_tW)(t,x(t,X))
+u(t,x(t,X))\,(\partial_yW)(t,x(t,X)).
\end{align*}
Thus, in Eulerian coordinates, it holds that
\[
\partial_t W(t,y)+u(t,y)\,\partial_yW(t,y)=0.
\]
This transport equation expresses the conservation of the marker along
vehicle trajectories.

It remains to express the non-local specific volume in Eulerian
coordinates. Using \eqref{eqn:rho_tau_u_v_W_w} and the integration by substitution, the equations in \eqref{eq:marker_Lagrange} give
\begin{equation}\label{eqn:W_u_P}
W(t,x(t,X))
=
u(t,x(t,X))
+
P\left(
\int_X^\infty\eta(Y-X)\,\tau(t,Y)\,\dd Y
\right).
\end{equation}
For fixed $t\in \mathbb{R}_{\geq 0}$, set $y=x(t,X)$ and
make the change of variables $z=x(t,Y)$. Since
$\partial_Yx(t,Y)=\tau(t,Y)$, we have
$\dd z=\tau(t,Y)\,\dd Y$. Moreover,
\cref{eqn_X_y_rho} gives
\[
Y-X
=\mathcal X(t,z)-\mathcal X(t,y)
=\int_y^z\rho(t,\xi)\,\dd\xi.
\]
The lower bound $\tau\geq\tau_{\min}>0$ ensures that
$x(t,Y)\to\infty$ as $Y\to\infty$. Consequently,
\[
\bar\tau(t,X)
=\int_X^\infty\eta(Y-X)\,\tau(t,Y)\,\dd Y
=\int_y^\infty
\eta\left(\int_y^z\rho(t,\xi)\,\dd\xi\right)\,\dd z.
\]
We therefore define the Eulerian non-local specific volume by
\[
\mathcal H_\eta[\rho](t,y)
\coloneqq
\int_y^\infty
\eta\left(\int_y^z\rho(t,\xi)\,\dd\xi\right)\,\dd z.
\]
Here, $\int_y^z\rho(t,\xi)\,\dd\xi$ is the Lagrangian marker separation between the physical positions $y$ and $z$.

Combining the preceding identities, we obtain the following
non-local Eulerian system:
\begin{equation}\label{eq:EPDE}
\begin{aligned}
\partial_t\rho(t,y)
+\partial_y\bigl(\rho(t,y)\,u(t,y)\bigr)&=0,\\
\partial_tW(t,y)+u(t,y)\,\partial_yW(t,y)&=0,
\end{aligned}
\qquad y>x_0(t), \quad t \in \mathbb{R}_{>0},
\end{equation}
in which $x_0(t)\coloneqq x(t,0)$ is the position associated
with the leftmost Lagrangian marker $X=0$ and hence the moving left boundary of the represented traffic region.
Choosing the initial spatial origin so that $x(0,0)=0$,
we have
\begin{equation}\label{eq:moving_boundary}
\dot x_0(t)=v(t,0)=u(t,x_0(t)),
\qquad x_0(0)=0.
\end{equation}
Thus, the boundary moves with the traffic, while the physical road may extend beyond the represented region.

The Lagrangian marker relation
\eqref{eq:marker_Lagrange} becomes
\begin{equation}\label{eq:marker_Euler}
W(t,y)
=u(t,y)+P\bigl(\mathcal H_\eta[\rho](t,y)\bigr),
\end{equation}
which closes the system.
In the case of equal-markers, $W(t,y)\equiv w^*$, and
the velocity is determined by
\begin{equation}
\label{eqn_u_P}
u(t,y)=w^*-P\bigl(\mathcal H_\eta[\rho](t,y)\bigr).
\end{equation}

\begin{definition}[Weak Eulerian solution in the equal-marker case]
\label{def:weak_Eulerian_solution}
Under the standing assumptions on $\eta$ and $P$,
let $1\leq\tau_{\min}\leq\tau_{\max}<\infty$,
fix $w^*\geq P(\tau_{\min})$, and suppose that
$\rho^{\mathrm{in}}\in L^\infty(\mathbb{R}_{>0})$ satisfies
\[
\frac{1}{\tau_{\max}}
\leq\rho^{\mathrm{in}}(y)
\leq\frac{1}{\tau_{\min}}
\quad\text{for almost every }y \in \mathbb{R}_{>0}.
\]
A triple $(\rho,W,x_0)$, with $W\equiv w^*$, is called
a weak Eulerian solution of
\eqref{eq:EPDE}--\eqref{eq:marker_Euler}
with initial data $(\rho^{\mathrm{in}},w^*,0)$
if the following statements are satisfied:
\begin{enumerate}[label=(\roman*)]
\item The moving boundary satisfies
\[
x_0\in W^{1,\infty}_{\mathrm{loc}}(\mathbb{R}_{\geq 0}),
\qquad
x_0(t)=\int_0^t u(s,x_0(s))\,\dd s,
\quad t \in \mathbb{R}_{\geq 0}.
\]
Here, the associated velocity $u$ is determined by
\eqref{eqn_u_P}. For almost every $t \in \mathbb{R}_{>0}$,
the boundary value $u(t,x_0(t))$ is defined by
the same formula, with the non-local integral
evaluated at $y=x_0(t)$.

\item In the moving domain
\[
\mathcal D_{x_0}
\coloneqq\left\{(t,y): y>x_0(t), \,\, t\in \mathbb{R}_{\geq 0}\right\},
\]
the density $\rho \in L^\infty(\mathcal D_{x_0})$ satisfies
\[
\frac{1}{\tau_{\max}}
\leq\rho(t,y)\leq\frac{1}{\tau_{\min}}
\quad\text{for almost every }(t,y)\in\mathcal D_{x_0}.
\]
\item Finally, for every
$\varphi\in C_c^1([0,\infty)\times\mathbb R)$,
\begin{equation}
\label{eq:weak_form_Euler}
\begin{aligned}
&\int_0^\infty\int_{x_0(t)}^\infty
\rho(t,y)\,\left(
\partial_t\varphi(t,y)
+u(t,y)\,\partial_y\varphi(t,y)
\right)\,\dd y\,\dd t +\int_0^\infty
\rho^{\mathrm{in}}(y)\,\varphi(0,y)\,\dd y
=0.
\end{aligned}
\end{equation}
\end{enumerate}
\end{definition}

\subsection{Rigorous derivation of the many-particle limit of the microscopic model}

\subsubsection{From the microscopic model to the non-local macroscopic Lagrangian system}

We now establish the many-particle limit of the non-local
microscopic Lagrangian system \eqref{eq:EODEs} as the
common vehicle length $\Delta X$ tends to zero.
Under the equal-marker assumption \cref{eq:A3_equal_w},
we show that suitable piecewise constant interpolants of the
discrete solutions converge, along subsequences, to a
weak solution of the non-local Lagrangian PDE system
\eqref{eq:LPDE}. To this end, we derive bounds on the solution,
spatial total variation estimates, and temporal regularity estimates, which are uniform in $\Delta X$.
These estimates provide the compactness needed to
pass to the subsequential limit in the discrete equations and
the non-local constitutive relation.

Let \(\tau^{\mathrm{in}}\in L^\infty(\mathbb{R}_{>0})\) be a prescribed
initial continuum specific volume  profile satisfying
\begin{equation}
\label{eqn:tau_initial}
\operatorname{TV}\bigl(\tau^{\mathrm{in}}\bigr)<\infty,
\qquad
1\leq \tau_{\min}\leq\tau^{\mathrm{in}}(X)
\leq\tau_{\max}<\infty
\quad\text{for almost every }X \in \mathbb{R}_{>0}.
\end{equation}

Fix a common initial Lagrangian marker
\(w^{*}\geq P(\tau_{\min})\). For each \(\ell>0\), let
\(\{(\tau_i(t),w_i(t))\}_{i\in\mathbb{N}_0}\) solve the
discrete Lagrangian system \eqref{eq:EODEs} with
\(\Delta X=\ell\) and initial data
\[
\tau_i(0)
=\frac{1}{\ell}\int_{i\,\ell}^{(i+1)\,\ell}
\tau^{\mathrm{in}}(X)\,\dd X,
\qquad
w_i(0)=w^{*},
\qquad i\in\mathbb{N}_0.
\]
The corresponding non-local specific volumes and velocities
are given by
\[
\bar{\tau}_i(t)
=\sum \limits_{k \geq i} \eta_{k-i}\,\tau_{k}(t),
\qquad
v_i(t)=w_i(t)-P(\bar{\tau}_i(t)),
\qquad i\in\mathbb{N}_0,
\]
where
\[
\eta_k
=\int_{k\,\ell}^{(k+1)\,\ell}\eta(s)\,\dd s,
\qquad k\in\mathbb{N}_0.
\]
Since the weights are nonnegative and normalized,
\(\tau_{\min} \leq \bar{\tau}_i(0)\leq\tau_{\max}\). The monotonicity of \(P\)
and the choice \(w^{*}\geq P(\tau_{\min})\) therefore ensure
that \(v_i(0)\geq0\) for every \(i\in\mathbb{N}_0\).
The dependence of the discrete solution on the common vehicle length \(\ell = \Delta X\) is suppressed for notational simplicity.

On the uniform Lagrangian grid \(X_i=i\,\ell\),\,
\(i\in\mathbb{N}_0\), we define the piecewise constant spatial interpolants
\begin{equation}\label{eq:interpolated_functions}
\begin{aligned}
\tau_\ell(t,X)
&\coloneqq\sum_{i\in\mathbb{N}_0}
\tau_i(t)\,\mathbbm{1}_{[i\ell,(i+1)\ell)}(X),\\
\bar{\tau}_\ell(t,X)
&\coloneqq\sum_{i\in\mathbb{N}_0}
\bar{\tau}_i(t)\,\mathbbm{1}_{[i\ell,(i+1)\ell)}(X),
\end{aligned}
\end{equation}
and
\begin{equation}\label{eq:interpolated_functions_2}
\begin{aligned}
w_\ell(t,X)
&\coloneqq\sum_{i\in\mathbb{N}_0}
w_i(t)\,\mathbbm{1}_{[i\ell,(i+1)\ell)}(X),\\
v_\ell(t,X)
&\coloneqq\sum_{i\in\mathbb{N}_0}
v_i(t)\,\mathbbm{1}_{[i\ell,(i+1)\ell)}(X),
\end{aligned}
\end{equation}
for \((t,X)\in\mathbb{R}_{\geq0}^2\), where
\(\mathbbm{1}_I(\cdot)\) denotes the indicator function of an interval \(I\). Conservation of the discrete markers implies that
\[
w_\ell(t,X)=w^{*}
\qquad\text{for all }(t,X)\in\mathbb{R}_{\geq0}^2.
\]

By construction, cell averaging preserves the initial bounds
and does not increase total variation:
\[
\tau_{\min}\leq\tau_\ell(0,X)\leq\tau_{\max},
\qquad
\operatorname{TV}\bigl(\tau_\ell(0,\cdot)\bigr)
\leq\operatorname{TV}(\tau^{\mathrm{in}}).
\]
Moreover, we have
\[
\tau_\ell(0,\cdot)\longrightarrow\tau^{\mathrm{in}}
\quad\text{in }~L^1_{\mathrm{loc}}(\mathbb{R}_{\geq 0})
\quad\text{as }~\ell\to0.
\]
Throughout this section, total variation is taken over \(\mathbb{R}_{> 0}\).

For any sequence \(\{f_i\}_{i\in\mathbb{N}_0}\), we define
the unscaled forward difference by
\[
D_+f_i\coloneqq f_{i+1}-f_i,
\qquad i\in\mathbb{N}_0.
\]
Next, we derive bounds on the spatial total variation and the temporal increments of \(\tau_\ell\), uniform in \(\ell\)
on every bounded time interval.

\begin{lemma}[Spatial total variation bound]
\label{prop:BV_estimates}
Under the preceding assumptions, let \(\tau_\ell\) be the
piecewise constant interpolant defined in
\eqref{eq:interpolated_functions}. Then, for every \(\ell \in \mathbb{R}_{>0}\) and \(t \in \mathbb{R}_{\geq 0}\),
\begin{equation}\label{eq:BV_bound}
\operatorname{TV}\bigl(\tau_\ell(t,\cdot)\bigr)
\leq
\operatorname{TV}\bigl(\tau_\ell(0,\cdot)\bigr)\,
\exp\left\{
\frac{8\,(\gamma+1)\,\eta(0)\,\tau_{\max}}
{\tau_{\min}^{\gamma+2}}\,t
\right\}.
\end{equation}
\end{lemma}

\begin{proof}

We first estimate the increments of the non-local specific volumes \(D_+\bar{\tau}_i(t)\)
and \(D_+p_i(t)\), where \(p_i(t)\) is the coefficient
relating \(D_+v_i(t)\) to \(D_+\bar{\tau}_i(t)\).
These estimates will be used to control the growth of the spatial total variation.

The conservation and equality of Lagrangian markers imply \(D_+w_i(0)=0\). Thus, for all \(i\in\mathbb{N}_0\)
and \(t\in \mathbb{R}_{\geq 0}\), the mean value theorem gives
\begin{equation}
\label{eqn:D_+_v}
D_+v_i(t)
=D_+w_i(0)
-\bigl(P(\bar{\tau}_{i+1}(t))-P(\bar{\tau}_i(t))\bigr)
=
p_i(t)\,D_+\bar{\tau}_i(t),
\end{equation}
where \(p_i(t)\coloneqq-P'(\xi_i(t))\) for some \(\xi_i(t)\) lying between \(\bar{\tau}_i(t)\) and
\(\bar{\tau}_{i+1}(t)\).

Since \(P'(\tau)=-\tau^{-\gamma-1} < 0\) for \(\tau \in \mathbb{R}_{>0}\) and
$\bar{\tau}_i(t) \geq \tau_{\min} > 0$ for all $i \in \mathbb{N}_{0}$ and $t \in \mathbb{R}_{\geq 0}$, we obtain
\[
0 < p_i(t)\leq\tau_{\min}^{-\gamma-1},
\qquad i\in\mathbb{N}_0,\quad t \in \mathbb{R}_{\geq 0}.
\]
Hence, the coefficients \(p_i\) are uniformly bounded in both vehicle index and time.

Applying the mean value theorem to \(P'\), and noting that
\[
0<P''(\tau)=(\gamma+1)\,\tau^{-\gamma-2}
\leq\frac{\gamma+1}{\tau_{\min}^{\gamma+2}}
\qquad\text{for }~\tau\geq\tau_{\min},
\]
we obtain
\begin{equation}\label{eq:bound_a_i_increment}
\begin{aligned}
|D_+p_i(t)|
&=|P'(\xi_{i+1}(t))-P'(\xi_i(t))|
\leq
\frac{\gamma+1}{\tau_{\min}^{\gamma+2}}\,
|\xi_{i+1}(t)-\xi_i(t)|\\
&\leq
\frac{\gamma+1}{\tau_{\min}^{\gamma+2}}\,
\left(
|\xi_{i+1}(t)-\bar{\tau}_{i+1}(t)|
+|\bar{\tau}_{i+1}(t)-\xi_i(t)|
\right)\\
&\leq
\frac{\gamma+1}{\tau_{\min}^{\gamma+2}}
\left(
|\bar{\tau}_{i+2}(t)-\bar{\tau}_{i+1}(t)|
+|\bar{\tau}_{i+1}(t)-\bar{\tau}_i(t)|
\right)\\
&=
\frac{\gamma+1}{\tau_{\min}^{\gamma+2}}
\left(
|D_+\bar{\tau}_{i+1}(t)|
+|D_+\bar{\tau}_i(t)|
\right), \quad i \in \mathbb{N}_{0},
\end{aligned}
\end{equation}
where the second inequality follows from the triangle inequality, and the last inequality follows from the locations of \(\xi_i(t)\) and
\(\xi_{i+1}(t)\) between their respective pairs of neighboring
non-local specific volumes.

Next, we estimate the increments of the non-local specific volume. Re-indexing the sums gives
\begin{align*}
D_+\bar{\tau}_i(t)
=\sum_{k=i+1}^{\infty}\eta_{k-i-1}\,\tau_k(t)
-\sum_{k=i}^{\infty}\eta_{k-i}\,\tau_k(t)
&=-\eta_0\,\tau_i(t)
+\sum_{k=i+1}^{\infty}
(\eta_{k-i-1}-\eta_{k-i})\,\tau_k(t)\\
&=-\eta_0\,\tau_i(t)
+\sum_{m=1}^{\infty}
(\eta_{m-1}-\eta_m)\,\tau_{i+m}(t), ~~i \in \mathbb{N}_0.
\end{align*}
Using the positivity of the specific volumes, the upper bound
from \cref{thm:Lagrangian_wellposedness}, and the monotonicity of
the weights \(\{\eta_k\}_{k \in \mathbb{N}_0}\), we obtain
\begin{equation}\label{eq:bound_bartau_i_increment}
|D_+\bar{\tau}_i(t)|
\leq
\tau_{\max}
\Big(
\eta_0+\sum_{m=1}^{\infty}(\eta_{m-1}-\eta_m)
\Big)
=2\,\eta_0\,\tau_{\max}
\leq 2\,\eta(0)\,\tau_{\max}\,\ell,\, \quad i \in \mathbb{N}_0,
\end{equation}
where the equality follows from \cref{rem:eta} and the last inequality follows from $\eta_0=\int_0^\ell\eta(s)\,\dd s\leq \ell\,\eta(0)$.

Substituting \eqref{eq:bound_bartau_i_increment} into
\eqref{eq:bound_a_i_increment} yields
\begin{equation}\label{eq:bound_a_i_increment_improved}
|D_+p_i(t)|
\leq
\frac{4\,(\gamma+1)\,\tau_{\max}\,\eta(0)}
{\tau_{\min}^{\gamma+2}}\,\ell, \quad i \in \mathbb{N}_0.
\end{equation}

We now turn to the evolution of the spatial total variation. By the definition of the piecewise constant interpolant
\(\tau_\ell\) in \eqref{eq:interpolated_functions}, its spatial total variation is given by
\[
\operatorname{TV}\bigl(\tau_\ell(t,\cdot)\bigr)
=\sum_{i\in\mathbb{N}_0}|D_+\tau_i(t)|,
\qquad t\geq0.
\]

Let \(\operatorname{sgn}\) denote the classical sign function with \(\operatorname{sgn}(0)=0\), so that
\(\operatorname{sgn}(a)\,a=|a|\) for every \(a\in\mathbb{R}\). Differentiating the above equality with respect to time yields, for almost every
\(t\in \mathbb{R}_{\geq 0}\),
\begin{align*}
&\frac{\dd}{\dd t}
\operatorname{TV}\bigl(\tau_\ell(t,\cdot)\bigr)
=\sum \limits_{i\in \mathbb{N}_{0}}
\operatorname{sgn}(D_+\tau_i(t))\,
\frac{\dd}{\dd t}D_+\tau_i(t) =\frac{1}{\ell}\sum \limits_{i \in \mathbb{N}_{0}}
\operatorname{sgn}(D_+\tau_i(t))\,
\bigl(D_+v_{i+1}(t)-D_+v_i(t)\bigr)
\intertext{by \cref{eqn:D_+_v}}
&=\frac{1}{\ell}\sum \limits_{i \in \mathbb{N}_{0}}
\operatorname{sgn}(D_+\tau_i(t))\,
\bigl(p_{i+1}(t)\,D_{+}\bar{\tau}_{i+1}(t) - p_{i}(t)\,D_{+}\bar{\tau}_{i}(t) \bigr)
\intertext{Re-indexing the first sum and separating the boundary term yields}
&= \frac{1}{\ell}\,\left[-\mathrm{sgn}(D_+ \tau_0(t))\,p_0(t)\,D_+ \bar{\tau}_0(t) + \sum \limits_{i=1}^{\infty} p_i(t)\,D_+ \bar{\tau}_i(t)\,\left(\mathrm{sgn}(D_+ \tau_{i-1}(t)) - \mathrm{sgn}(D_+ \tau_i(t))\right) \right]
\intertext{Using
\(D_+\bar{\tau}_i(t)
=\sum\limits_{j=i}^{\infty}\eta_{j-i}D_+\tau_j(t)\)
and interchanging the absolutely convergent sums, we obtain}
&=\frac{1}{\ell}\,\Big(-\mathrm{sgn}(D_+ \tau_0(t))\,p_0(t)\,\sum_{m=0}^{\infty} \eta_m\,D_+ \tau_m(t) \\
& \qquad \qquad + \sum_{j=1}^{\infty} D_+ \tau_j(t)\,\sum_{i=1}^j p_i(t)\,\eta_{j-i}\,\big(\mathrm{sgn}(D_+ \tau_{i-1}(t)) - \mathrm{sgn}(D_+ \tau_i(t))\big)\Big) \\
&= \frac{1}{\ell}\,\left[-p_0(t)\,\eta_0\,|D_+ \tau_0(t)| + \sum_{j= 1}^{\infty} A_j(t)\,D_+ \tau_j(t)\right],
\end{align*}

where for \(j \geq 1\),
\begin{align*}
A_j(t) &\coloneqq -p_0(t)\,\eta_j\,\mathrm{sgn}(D_+ \tau_0(t)) + \sum_{i=1}^j p_i(t)\,\eta_{j-i}\,\left(\mathrm{sgn}(D_+ \tau_{i-1}(t)) - \mathrm{sgn}(D_+ \tau_i(t))\right) \\
&= \sum_{i=0}^{j-1} (p_{i+1}(t)\,\eta_{j-i-1}-p_i(t)\,\eta_{j-i})\,\mathrm{sgn}(D_+ \tau_i(t)) - p_j(t)\,\eta_0\,\mathrm{sgn}(D_+ \tau_j(t)).
\end{align*}
Substituting this expression and using the identity
\[
p_{i+1}(t)\,\eta_{j-i-1}-p_i(t)\,\eta_{j-i}
=
\eta_{j-i-1}\,D_+p_i(t)
+p_i(t)\,\bigl(\eta_{j-i-1}-\eta_{j-i}\bigr),
\]
we conclude that
\begin{equation}\label{eq:evolution_TV}
\begin{aligned}
&\frac{\dd}{\dd t} \mathrm{TV}(\tau_\ell(t,\cdot)) = -\frac{\eta_0}{\ell}\,\sum \limits_{j =0}^{\infty} p_j(t)\,|D_+ \tau_j(t)| + \frac{1}{\ell}\,\sum \limits_{j=1}^{\infty} D_+ \tau_j(t)\,\sum_{i=0}^{j-1} \left(p_{i+1}(t)\,\eta_{j-i-1}-p_i(t)\,\eta_{j-i}\right)\,\mathrm{sgn}(D_+ \tau_i(t)) \\
&\quad = -\frac{\eta_0}{\ell}\,\sum\limits_{j=0}^{\infty} p_j(t)\,|D_+ \tau_j(t)| + \frac{1}{\ell}\,\sum_{j=1}^{\infty} D_+ \tau_j(t)\,\sum_{i=0}^{j-1} \left[\eta_{j-i-1}\,D_+ p_i(t) + p_i(t)\,(\eta_{j-i-1} - \eta_{j-i})\right]\,\mathrm{sgn}(D_+ \tau_i(t)).
\end{aligned}
\end{equation}

We first estimate the term involving \(D_+p_i(t)\).
Interchanging the absolutely convergent sums and applying
the triangle inequality, we obtain
\begin{equation}\label{eq:I1}
\begin{aligned}
& \left|
\frac{1}{\ell}\sum_{j=1}^{\infty}D_+\tau_j(t)\,
\sum_{i=0}^{j-1}\eta_{j-i-1}\,D_+p_i(t)\,
\operatorname{sgn}(D_+\tau_i(t))
\right|
=
\left|
\frac{1}{\ell}\sum_{i=0}^{\infty}
D_+p_i(t)\,\operatorname{sgn}(D_+\tau_i(t))
\sum_{j=i+1}^{\infty}\eta_{j-i-1}\,D_+\tau_j(t)
\right|\\
&\leq
\frac{1}{\ell}\sum_{i=0}^{\infty}\sum_{m=1}^{\infty}
\eta_{m-1}\,|D_+p_i(t)|\,|D_+\tau_{i+m}(t)| \leq
\frac{4\,(\gamma+1)\,\tau_{\max}\,\eta(0)}
{\tau_{\min}^{\gamma+2}}
\sum_{m=1}^{\infty}\eta_{m-1}\,
\sum_{i=0}^{\infty}|D_+\tau_{i+m}(t)|\\
&\qquad \qquad \qquad \qquad \qquad \qquad \qquad \qquad \qquad\leq
\frac{4\,(\gamma+1)\,\tau_{\max}\,\eta(0)}
{\tau_{\min}^{\gamma+2}}\,
\operatorname{TV}\bigl(\tau_\ell(t,\cdot)\bigr),
\end{aligned}
\end{equation}
where the second inequality follows from
\eqref{eq:bound_a_i_increment_improved} and
the last inequality uses
\[
\sum_{i=0}^{\infty}|D_+\tau_{i+m}(t)|
=\sum_{j=m}^{\infty}|D_+\tau_j(t)|
\leq\operatorname{TV}\bigl(\tau_\ell(t,\cdot)\bigr),
\qquad m\geq1,
\]
together with the normalization
\(\sum_{m=1}^{\infty}\eta_{m-1}=1\).

Next, we estimate the term involving the differences of the weights. Since \(p_j(t)\geq0\) and
\(\eta_{j-i-1}-\eta_{j-i}\geq0\) for \(0\leq i<j\),
we write \(p_i(t)=(p_i(t)-p_j(t))+p_j(t)\) and obtain
\begin{equation}\label{eq:I2}
\begin{aligned}
&\left|
\frac{1}{\ell}\sum_{j=1}^{\infty}D_+\tau_j(t)\,
\sum_{i=0}^{j-1}p_i(t)\,
(\eta_{j-i-1}-\eta_{j-i})\,
\operatorname{sgn}(D_+\tau_i(t))
\right|\\
&\leq
\frac{1}{\ell}\sum_{j=1}^{\infty}|D_+\tau_j(t)|\,
\sum_{i=0}^{j-1}|p_i(t)-p_j(t)|\,
(\eta_{j-i-1}-\eta_{j-i})+
\frac{1}{\ell}\sum_{j=1}^{\infty}p_j(t)\,|D_+\tau_j(t)|\,
\sum_{i=0}^{j-1}(\eta_{j-i-1}-\eta_{j-i})\\
&\leq
\frac{1}{\ell}\sum_{j=1}^{\infty}|D_+\tau_j(t)|\,
\sum_{i=0}^{j-1}
\left(\sum_{k=i}^{j-1}|D_+p_k(t)|\right)
(\eta_{j-i-1}-\eta_{j-i})+
\frac{\eta_0}{\ell}
\sum_{j=1}^{\infty}p_j(t)\,|D_+\tau_j(t)|\\
&\leq
\frac{4\,(\gamma+1)\,\tau_{\max}\,\eta(0)}
{\tau_{\min}^{\gamma+2}}
\sum_{j=1}^{\infty}|D_+\tau_j(t)|\,
\sum_{i=0}^{j-1}(j-i)\,(\eta_{j-i-1}-\eta_{j-i})+
\frac{\eta_0}{\ell}
\sum_{j=1}^{\infty}p_j(t)\,|D_+\tau_j(t)|\\
&\leq
\frac{4\,(\gamma+1)\,\tau_{\max}\,\eta(0)}
{\tau_{\min}^{\gamma+2}}
\operatorname{TV}\bigl(\tau_\ell(t,\cdot)\bigr)
+
\frac{\eta_0}{\ell}
\sum_{j=1}^{\infty}p_j(t)\,|D_+\tau_j(t)|.
\end{aligned}
\end{equation}
Here, the second inequality uses $|p_i(t)-p_j(t)|
\leq\sum_{k=i}^{j-1}|D_+p_k(t)|$
and the telescoping identity \[\sum_{i=0}^{j-1}(\eta_{j-i-1}-\eta_{j-i}) =\eta_0-\eta_j\leq\eta_0.\]
The third inequality follows from
\eqref{eq:bound_a_i_increment_improved}.
Finally, the normalization and non-negativity of the weights give
\[
\begin{aligned}
\sum_{i=0}^{j-1}(j-i)\,(\eta_{j-i-1}-\eta_{j-i})
=\sum_{m=1}^{j}m\,(\eta_{m-1}-\eta_m)
=\sum_{m=0}^{j-1}\eta_m-j\,\eta_j \leq\sum_{m=0}^{\infty}\eta_m=1,
\end{aligned}
\]
which yields the last inequality.

Combining \eqref{eq:I1} and \eqref{eq:I2} with
\eqref{eq:evolution_TV}, canceling the corresponding terms
for \(j\geq1\), and discarding the remaining non-positive
boundary term, we obtain, for almost every \(t>0\),
\[
\frac{\dd}{\dd t}
\operatorname{TV}\bigl(\tau_\ell(t,\cdot)\bigr)
\leq
\frac{8\,(\gamma+1)\,\tau_{\max}\,\eta(0)}
{\tau_{\min}^{\gamma+2}}\,
\operatorname{TV}\bigl(\tau_\ell(t,\cdot)\bigr),
\]
from which the desired estimate \eqref{eq:BV_bound} follows from the Gronwall's inequality.
\end{proof}

The spatial total variation bound also provides control
on the temporal increments in the \(L^1\) norm.

\begin{lemma}[Temporal regularity]
\label{prop:time_regularity}
Under the assumptions of \cref{prop:BV_estimates}, for every
\(\ell \in \mathbb{R}_{>0}\) and \(t_1, t_2 \in \mathbb{R}_{\geq 0}\) with \(t_1<t_2\), it holds that
\begin{equation}\label{eq:Lipschitz_in_time}
\begin{aligned}
&\|\tau_\ell(t_2,\cdot)-\tau_\ell(t_1,\cdot)\|_{L^1(\mathbb{R}_{\geq0})}\leq
(t_2-t_1)\,
\frac{\operatorname{TV}\bigl(\tau_\ell(0,\cdot)\bigr)}
{\tau_{\min}^{\gamma+1}}\,
\exp\left\{
\frac{8\,(\gamma+1)\,\eta(0)\,\tau_{\max}}
{\tau_{\min}^{\gamma+2}}\,t_2
\right\}.
\end{aligned}
\end{equation}
\end{lemma}
   \begin{proof}
The non-negativity and normalization of the weights imply that
\begin{align*}
\sum_{i=0}^{\infty}|D_+\bar{\tau}_i(t)|
&=\sum_{i=0}^{\infty}
\left|\sum_{m=0}^{\infty}\eta_m\,D_+\tau_{i+m}(t)\right| \leq\sum_{m=0}^{\infty}\eta_m
\sum_{i=0}^{\infty}|D_+\tau_{i+m}(t)| \leq\sum_{m=0}^{\infty}\eta_m
\operatorname{TV}\bigl(\tau_\ell(t,\cdot)\bigr) =\operatorname{TV}\bigl(\tau_\ell(t,\cdot)\bigr).
\end{align*}
Here, the interchange of the nonnegative summations is justified by Tonelli's theorem.

For \(0\leq t_1<t_2<\infty\), splitting the spatial integral
over the grid cells and using
\(\ell\,\dot{\tau}_i=D_+v_i\), we obtain
\begin{equation}\label{eq:Lipschitz_in_time_derivation}
\begin{aligned}
&\|\tau_\ell(t_2,\cdot)-\tau_\ell(t_1,\cdot)\|_{L^1(\mathbb{R}_{\geq 0})}=
\sum_{i=0}^{\infty}\int_{i\ell}^{(i+1)\ell}
|\tau_\ell(t_2,X)-\tau_\ell(t_1,X)|\,\dd X=
\ell\,\sum_{i=0}^{\infty}|\tau_i(t_2)-\tau_i(t_1)|\\
&\quad=
\sum_{i=0}^{\infty}
\left|\int_{t_1}^{t_2}D_+v_i(s)\,\dd s\right|\leq
\int_{t_1}^{t_2}\sum_{i=0}^{\infty}|D_+v_i(s)|\,\dd s \leq
\frac{1}{\tau_{\min}^{\gamma+1}}
\int_{t_1}^{t_2}\sum_{i=0}^{\infty}
|D_+\bar{\tau}_i(s)|\,\dd s\\
&\quad\leq
\frac{1}{\tau_{\min}^{\gamma+1}}
\int_{t_1}^{t_2}
\operatorname{TV}\bigl(\tau_\ell(s,\cdot)\bigr)\,\dd s\leq
\frac{\operatorname{TV}\bigl(\tau_\ell(0,\cdot)\bigr)}
{\tau_{\min}^{\gamma+1}}
\int_{t_1}^{t_2}
\exp\left\{
\frac{8\,(\gamma+1)\,\eta(0)\,\tau_{\max}}
{\tau_{\min}^{\gamma+2}}\,s
\right\}\,\dd s\\
&\quad\leq
(t_2-t_1)\,
\frac{\operatorname{TV}\bigl(\tau_\ell(0,\cdot)\bigr)}
{\tau_{\min}^{\gamma+1}}\,
\exp\left\{
\frac{8\,(\gamma+1)\,\eta(0)\,\tau_{\max}}
{\tau_{\min}^{\gamma+2}}\,t_2
\right\}.
\end{aligned}
\end{equation}
The first inequality follows from the triangle inequality
and Tonelli's theorem. The second uses \eqref{eqn:D_+_v} and \(0<p_i(t)\leq\tau_{\min}^{-\gamma-1}\).
The third follows from the preceding estimate on
\(\sum_{i=0}^{\infty}|D_+\bar{\tau}_i|\), while the final
two inequalities follow from \cref{prop:BV_estimates}
and \(s\leq t_2\), respectively. This completes the proof.
\end{proof}

Building upon the estimates established in \cref{prop:BV_estimates} and \cref{prop:time_regularity}, we now prove the following convergence guarantee:

\begin{lemma}[Local compactness]
\label{lem:local_compactness}
Let the assumptions of \cref{prop:BV_estimates} and \cref{prop:time_regularity} be satisfied. Let \(\{\ell_n\}_{n\in\mathbb{N}}\) be a sequence of positive
vehicle lengths with \(\lim \limits_{n \to \infty} \ell_n \to 0\). Then, there exist a
subsequence, still denoted by \(\{\ell_n\}_{n\in\mathbb{N}}\), and a function
\[
\tau^{*}\in
C\bigl(\mathbb{R}_{\geq 0};L^1_{\mathrm{loc}}(\mathbb{R}_{\geq 0})\bigr)
\]
such that
\[
\tau_{\ell_n}\longrightarrow\tau^{*}
\quad\text{in }~
C\bigl(\mathbb{R}_{\geq 0};L^1_{\mathrm{loc}}(\mathbb{R}_{\geq 0})\bigr).
\]
Specifically, for every \(T,R \in \mathbb{R}_{>0}\),
\[
\sup_{t\in[0,T]}
\|\tau_{\ell_n}(t,\cdot)-\tau^{*}(t,\cdot)\|_{L^1(0,R)}
\longrightarrow0
\qquad\text{as }~n\to\infty.
\]
\end{lemma}

\begin{proof}
Let \(\{\ell_n\}_{n\in\mathbb{N}}\) be a sequence of positive
vehicle lengths such that \(\ell_n \to 0 \) as \(n\to\infty\), fix \(T,R \in \mathbb{R}_{>0}\), and set
\begin{equation}
\label{eqn:C}
C\coloneqq
\tfrac{8\,(\gamma+1)\,\eta(0)\,\tau_{\max}}
{\tau_{\min}^{\gamma+2}}.
\end{equation}
The initial bounds established above and in
\cref{thm:Lagrangian_wellposedness} imply
\[
\tau_{\min}\leq\tau_\ell(t,X)\leq\tau_{\max}
\qquad\text{for all }\ell \in \mathbb{R}_{>0},\ t \in \mathbb{R}_{>0},\ X \in \mathbb{R}_{\geq 0}.
\]
In particular,
\[
\|\tau_\ell(t,\cdot)\|_{L^1(0,R)}
\leq R\,\tau_{\max}.
\]
Moreover, \cref{prop:BV_estimates} and the initial
cell-average estimate lead us to
\begin{align*}
\operatorname{TV}\bigl(\tau_\ell(t,\cdot);(0,R)\bigr) \leq
\operatorname{TV}\bigl(\tau_\ell(t,\cdot)\bigr) \leq
\operatorname{TV}\bigl(\tau_\ell(0,\cdot)\bigr)\,\expo^{Ct} \leq
\operatorname{TV}\bigl(\tau^{\mathrm{in}}\bigr)\,\expo^{CT},
\qquad t\in[0,T].
\end{align*}
Thus, for each fixed \(t\in[0,T]\), the family
\(\{\tau_{\ell_n}(t,\cdot)\}_{n\geq1}\) is bounded in
\(BV(0,R)\). By the compact embedding of \(BV(0,R)\)
into \(L^1(0,R)\), it is relatively compact in \(L^1(0,R)\).

In addition, \cref{prop:time_regularity} and the initial
total variation bound yield
\[
\|\tau_\ell(t,\cdot)-\tau_\ell(s,\cdot)\|_{L^1(0,R)}
\leq
\frac{\operatorname{TV}\bigl(\tau^{\mathrm{in}}\bigr)\,\expo^{CT}}
{\tau_{\min}^{\gamma+1}}\,|t-s|,
\qquad s,t\in[0,T].
\]
Consequently, the maps \(t\mapsto\tau_{\ell_n}(t,\cdot)\)
are equicontinuous with values in \(L^1(0,R)\).
The metric-space Arzelà--Ascoli theorem therefore gives
a subsequence converging in \(C([0,T];L^1(0,R))\).

Applying this argument successively with \(T=R=n\),
\(n \in\mathbb{N}_+\), and taking a diagonal subsequence,
we obtain a single subsequence, still denoted by \(\ell_n\),
and a function
\[
\tau^{*}\in
C\bigl(\mathbb{R}_{\geq 0};L^1_{\mathrm{loc}}(\mathbb{R}_{\geq 0})\bigr)
\]
such that, for every \(T,R>0\),
\[
\sup_{t\in[0,T]}
\|\tau_{\ell_n}(t,\cdot)-\tau^{*}(t,\cdot)\|_{L^1(0,R)}
\longrightarrow0.
\]
\noindent This completes the proof.
\end{proof}

\begin{remark}
The limit \(\tau^{*}\in
C\bigl(\mathbb{R}_{\geq 0};L^1_{\mathrm{loc}}(\mathbb{R}_{\geq 0})\bigr)\) inherits the initial data, the uniform bounds, and the spatial total variation estimate. Indeed, the convergence at \(t=0\), together with the local \(L^1\) convergence of the cell-average initial data, implies
\[
\tau^{*}(0,\cdot)=\tau^{\mathrm{in}}
\quad\text{in }~L^1_{\mathrm{loc}}(\mathbb{R}_{\geq 0}).
\]
For each fixed \(t \in \mathbb{R}_{\geq 0}\), the uniform lower and upper bounds
pass to the local \(L^1\) limit, yielding
\[
\tau_{\min}\leq\tau^{*}(t,X)\leq\tau_{\max}
\qquad\text{for almost every }X \in \mathbb{R}_{>0}.
\]

Moreover, lower semicontinuity of total variation and
\cref{prop:BV_estimates} imply, for every \(t \in \mathbb{R}_{\geq 0}\) and \(R \in \mathbb{R}_{>0}\),
\begin{align*}
\operatorname{TV}\bigl(\tau^{*}(t,\cdot);(0,R)\bigr)
&\leq
\liminf_{n\to\infty}
\operatorname{TV}\bigl(\tau_{\ell_n}(t,\cdot);(0,R)\bigr)\leq
\operatorname{TV}\bigl(\tau^{\mathrm{in}}\bigr)\,\expo^{Ct},
\end{align*}
where the constant \(C\) is defined in \cref{eqn:C}. Letting \(R\to\infty\) allows us to arrive at
\[
\operatorname{TV}\bigl(\tau^{*}(t,\cdot)\bigr)
\leq
\operatorname{TV}\bigl(\tau^{\mathrm{in}}\bigr)\,
\expo^{Ct},
\qquad t\in \mathbb{R}_{\geq 0}.
\]
\end{remark}

We next establish convergence of the non-local specific volumes
and the corresponding velocities along the subsequence \(\{\ell_n\}_{n\in\mathbb{N}}\)
obtained in \cref{lem:local_compactness}.

\begin{lemma}[Convergence of the non-local specific volumes and velocities]
\label{lem:convergence_averages_velocities}
Under the assumptions of \cref{lem:local_compactness}, let
\(\{\ell_n\}_{n\in\mathbb{N}}\) be the subsequence obtained there,
so that
\[
\tau_{\ell_n}\longrightarrow\tau^{*} \text{ as }~ n \to \infty
\quad\text{in }~
C\bigl(\mathbb{R}_{\geq 0};L^1_{\mathrm{loc}}(\mathbb{R}_{\geq 0})\bigr).
\]
Define
\[
\bar{\tau}^{*}(t,X)
\coloneqq
\int_0^\infty\eta(s)\,\tau^{*}(t,X+s)\,\dd s,
\qquad
v^{*}(t,X)
\coloneqq w^{*}-P\bigl(\bar{\tau}^{*}(t,X)\bigr),
\qquad t,X\geq0,
\]
where \(\eta\) is the smooth, nonincreasing probability
density used to define the weights in \cref{A1:eta_k},
and \(P(\tau)=\tau^{-\gamma}/\gamma\) is the specific volume traffic pressure function.
Then, as \(n\to\infty\),
\begin{equation}\label{eq:conv_tau_bar_ell_and_v_ell}
\begin{aligned}
\bar{\tau}_{\ell_n}&\longrightarrow\bar{\tau}^{*},\\
v_{\ell_n}&\longrightarrow v^{*},
\end{aligned}
\qquad\text{in }~
C\bigl(\mathbb{R}_{\geq 0};L^1_{\mathrm{loc}}(\mathbb{R}_{\geq 0})\bigr).
\end{equation}
Equivalently, for every \(T,R>0\),
\[
\sup_{t\in[0,T]}
\left(
\|\bar{\tau}_{\ell_n}(t,\cdot)
-\bar{\tau}^{*}(t,\cdot)\|_{L^1(0,R)}
+
\|v_{\ell_n}(t,\cdot)
-v^{*}(t,\cdot)\|_{L^1(0,R)}
\right)
\longrightarrow0.
\]
\end{lemma}

\begin{proof}
Let \(\{\ell_n\}_{n\in\mathbb{N}}\) be the subsequence obtained
in \cref{lem:local_compactness}. Fix \(T,R \in \mathbb{R}_{>0}\), and let \(C\)
be the constant defined in the proof of \cref{lem:local_compactness}.
For \(\ell \in \mathbb{R}_{>0}\), define
\[
\lfloor X\rfloor_\ell
\coloneqq \ell\left\lfloor\frac{X}{\ell}\right\rfloor,
\qquad X \in \mathbb{R}_{\geq 0}.
\]
Here, \(\lfloor a\rfloor\) denotes the largest integer less than or equal to \(a \in \mathbb{R}\), so that $\lfloor X \rfloor_\ell = i\,\ell$ for $X \in [i\,\ell, (i+1)\,\ell)$.

By the definitions of the weights and the interpolants,
for \(X\in[i\ell,(i+1)\ell)\), we have
\begin{align*}
\bar{\tau}_\ell(t,X)
&=\bar{\tau}_i(t)
=\sum_{m=0}^{\infty}\eta_m\,\tau_{i+m}(t) =\sum_{m=0}^{\infty}
\int_{m\,\ell}^{(m+1)\,\ell}
\eta(s)\,\tau_{i+m}(t)\,\dd s\\
&=\sum_{m=0}^{\infty}
\int_{m\,\ell}^{(m+1)\,\ell}
\eta(s)\,\tau_\ell(t,i\,\ell+s)\,\dd s =\int_0^\infty
\eta(s)\,\tau_\ell(t,\lfloor X\rfloor_\ell+s)\,\dd s.
\end{align*}
Indeed, for \(s\in[m\,\ell,(m+1)\,\ell)\), \(m \in \mathbb{N}_0\), the point \(i\ell+s\)
belongs to the cell \([(i+m)\,\ell,(i+m+1)\,\ell)\), on which
\(\tau_\ell(t,\cdot)=\tau_{i+m}(t), t\in \mathbb{R}_{\geq 0}\).

Using this representation and the definition of
\(\bar{\tau}^{*}\), the triangle inequality gives
\begin{equation}\label{eq:split_diff}
\begin{aligned}
|\bar{\tau}_{\ell_n}(t,X)-\bar{\tau}^{*}(t,X)|
&\leq
\int_0^\infty\eta(s)\,
\left|
\tau_{\ell_n}(t,\lfloor X\rfloor_{\ell_n}+s)
-\tau_{\ell_n}(t,X+s)
\right|\,\dd s\\
&\qquad+
\int_0^\infty\eta(s)\,
\left|
\tau_{\ell_n}(t,X+s)-\tau^{*}(t,X+s)
\right|\,\dd s.
\end{aligned}
\end{equation}

We first estimate the spatial integral of the first term.
For fixed \(t,s\geq0\) and
\(X\in[i\,\ell_n,(i+1)\,\ell_n)\), the difference
\[
\left|
\tau_{\ell_n}(t,i\,\ell_n+s)-\tau_{\ell_n}(t,X+s)
\right|
\]
is bounded by the sum of the magnitudes of the jumps of the piecewise constant step function
\(\tau_{\ell_n}(t,\cdot)\) in \((i\,\ell_n+s,X+s]\).
Integrating over each cell and summing, since each jump contributes
at most \(\ell_n\) times its magnitude, and since the cells have length \(\ell_n\) and the corresponding shifted cells are
disjoint, we deduce that
\[
\int_0^R
\left|
\tau_{\ell_n}(t,\lfloor X\rfloor_{\ell_n}+s)
-\tau_{\ell_n}(t,X+s)
\right|\,\dd X
\leq
\ell_n\operatorname{TV}\bigl(\tau_{\ell_n}(t,\cdot)\bigr).
\]
Applying Tonelli's theorem and using
\(\int_0^\infty\eta(s)\,\dd s=1\), we obtain
\begin{align*}
&\int_0^R\int_0^\infty\eta(s)
\left|
\tau_{\ell_n}(t,\lfloor X\rfloor_{\ell_n}+s)
-\tau_{\ell_n}(t,X+s)
\right|\,\dd s\,\dd X\\
&\quad=
\int_0^\infty\eta(s)\int_0^R
\left|
\tau_{\ell_n}(t,\lfloor X\rfloor_{\ell_n}+s)
-\tau_{\ell_n}(t,X+s)
\right|\,\dd X\,\dd s\leq
\ell_n\operatorname{TV}\bigl(\tau_{\ell_n}(t,\cdot)\bigr).
\end{align*}
By \eqref{eq:BV_bound} and the initial cell-average estimate,
\[
\ell_n\operatorname{TV}\bigl(\tau_{\ell_n}(t,\cdot)\bigr)
\leq
\ell_n\operatorname{TV}\bigl(\tau^{\mathrm{in}}\bigr)\,\expo^{CT},
\qquad t\in[0,T].
\]
The right-hand side clearly tends to zero as \(n\to\infty\),
uniformly for \(t\in[0,T]\).

For the second term, Tonelli's theorem and the substitution
\(Y=X+s\) yield that
\begin{equation*}
\int_0^R\int_0^\infty\eta(s)\,
|\tau_{\ell_n}(t,X+s)-\tau^{*}(t,X+s)|\,\dd s\,\dd X
=
\int_0^\infty\eta(s)
\int_s^{R+s}
|\tau_{\ell_n}(t,Y)-\tau^{*}(t,Y)|\,\dd Y\,\dd s.
\end{equation*}
For some (potentially large) \(S>0\) to be determined, splitting the outer integral at \(S\) gives
\begin{align*}
&\int_0^\infty\eta(s)
\int_s^{R+s}
|\tau_{\ell_n}(t,Y)-\tau^{*}(t,Y)|\,\dd Y\,\dd s\\
&\qquad = \int_0^S \eta(s)\,\int_s^{R+s} |\tau_{\ell_n}(t,Y)-\tau(t,Y)|\,\dd Y\, \dd s + \int_S^\infty \eta(s)\,\int_s^{R+s} |\tau_{\ell_n}(t,Y)-\tau(t,Y)|\,\dd Y\,\dd s \\
&\qquad \leq \|\tau_{\ell_n}(t,\cdot)-\tau(t,\cdot)\|_{L^1([0,R+S])}\,\underbrace{\int_0^S \eta(s)\,\dd s}_{\leq 1} + 2\,R\,\tau_{\max}\,\int_S^\infty \eta(s)\,\dd s
\end{align*}
where the last inequality follows from the bound $|\tau_{\ell_n}(t,X)-\tau(t,X)| \leq 2\,\tau_{\max}$ for almost every $X \in \mathbb{R}_{\geq 0}$.

Let \(\varepsilon>0\) be arbitrary but fixed. Since \(\eta\) is a smooth probability density,
we may choose \(S>0\) to be sufficiently large so that
\[
2\,R\,\tau_{\max}\int_S^\infty\eta(s)\,\dd s
<\frac{\varepsilon}{3}.
\]
For this fixed \(S\), \cref{lem:local_compactness} provides
\(N_1\in\mathbb{N}\) such that
\[
\sup_{t\in[0,T]}
\|\tau_{\ell_n}(t,\cdot)-\tau^{*}(t,\cdot)\|_{L^1(0,R+S)}
<\frac{\varepsilon}{3},
\qquad n\geq N_1.
\]
Moreover, since \(\ell_n\to0\) and
\[
\operatorname{TV}\bigl(\tau_{\ell_n}(0,\cdot)\bigr)
\leq\operatorname{TV}\bigl(\tau^{\mathrm{in}}\bigr)<\infty,
\]
there exists \(N_2\in\mathbb{N}\) such that
\[
\ell_n\,\operatorname{TV}\bigl(\tau^{\mathrm{in}}\bigr)\,\expo^{CT}
<\frac{\varepsilon}{3},
\qquad n\geq N_2.
\]
Combining these bounds with the preceding estimates yields
\[
\sup_{t\in[0,T]}
\|\bar{\tau}_{\ell_n}(t,\cdot)
-\bar{\tau}^{*}(t,\cdot)\|_{L^1(0,R)}
<\varepsilon,
\qquad n\geq\max\{N_1,N_2\}.
\]
Since \(\varepsilon>0\) was arbitrary, this proves the uniform convergence in time $t \in [0,T]$ of $\bar{\tau}_{\ell_n}(t,\cdot)$ towards $\bar{\tau}^{*}(t,\cdot)$ in $L^1(0,R)$.

To verify time continuity, we use the definitions of the
interpolants, the triangle inequality, and Tonelli's theorem to obtain
\begin{align*}
&\|\bar{\tau}_\ell(t,\cdot)-\bar{\tau}_\ell(s,\cdot)\|_{L^1(0,R)} \leq
\ell\sum_{i=0}^{\infty}|\bar{\tau}_i(t)-\bar{\tau}_i(s)|=
\ell\sum_{i=0}^{\infty}
\left|
\sum_{m=0}^{\infty}\eta_m\,
\bigl(\tau_{i+m}(t)-\tau_{i+m}(s)\bigr)
\right|\\
&\quad\leq
\ell\sum_{m=0}^{\infty}\eta_m\,
\sum_{j=m}^{\infty}|\tau_j(t)-\tau_j(s)| \leq
\ell\sum_{m=0}^{\infty}\eta_m\,
\sum_{j=0}^{\infty}|\tau_j(t)-\tau_j(s)|\\
&\quad=
\|\tau_\ell(t,\cdot)-\tau_\ell(s,\cdot)\|_{L^1(\mathbb{R}_{\geq 0})}\leq
\frac{\operatorname{TV}\bigl(\tau^{\mathrm{in}}\bigr)\,\expo^{CT}}
{\tau_{\min}^{\gamma+1}}\,|t-s|,
\qquad s,t\in[0,T],
\end{align*}
where the last
inequality follows from \cref{prop:time_regularity}
and the initial total variation bound.

Moreover, by the triangle inequality,
\begin{align*}
\|\bar{\tau}^{*}(t,\cdot)-\bar{\tau}^{*}(s,\cdot)\|_{L^1(0,R)} & \leq
\|\bar{\tau}^{*}(t,\cdot)-\bar{\tau}_{\ell_n}(t,\cdot)\|_{L^1(0,R)} +
\|\bar{\tau}_{\ell_n}(t,\cdot)
-\bar{\tau}_{\ell_n}(s,\cdot)\|_{L^1(0,R)}\\
& \quad +
\|\bar{\tau}_{\ell_n}(s,\cdot)-\bar{\tau}^{*}(s,\cdot)\|_{L^1(0,R)}.
\end{align*}
Letting \(n\to\infty\) gives
\[
\|\bar{\tau}^{*}(t,\cdot)-\bar{\tau}^{*}(s,\cdot)\|_{L^1(0,R)}
\leq
\frac{\operatorname{TV}\bigl(\tau^{\mathrm{in}}\bigr)\,\expo^{CT}}
{\tau_{\min}^{\gamma+1}}\,|t-s|.
\]
Thus, \(\bar{\tau}^{*}\) is continuous in time with values
in \(L^1(0,R)\). Together with the previously established
uniform-in-time convergence, and since \(T,R>0\) are both
arbitrary, this proves
\[
\bar{\tau}_{\ell_n}\longrightarrow\bar{\tau}^{*}
\quad\text{in }~
C\bigl(\mathbb{R}_{\geq 0};L^1_{\mathrm{loc}}(\mathbb{R}_{\geq 0})\bigr).
\]

\noindent Finally, nonnegativity and normalization of the kernel
and the weights imply
\[
\tau_{\min}\leq
\bar{\tau}_{\ell_n}(t,X),\,\,\,\,\bar{\tau}^{*}(t,X)
\leq\tau_{\max}.
\]
Since \(P'(\tau)=-\tau^{-\gamma-1}\), the function \(P\)
is Lipschitz in \([\tau_{\min},\tau_{\max}]\), with
Lipschitz constant \(\tau_{\min}^{-\gamma-1}\).
Using
\[
v_{\ell_n}=w^{*}-P(\bar{\tau}_{\ell_n}),
\qquad
v^{*}=w^{*}-P(\bar{\tau}^{*}),
\]
we obtain
\begin{equation*}
\sup_{t\in[0,T]}
\|v_{\ell_n}(t,\cdot)-v^{*}(t,\cdot)\|_{L^1(0,R)}
\leq
\frac{1}{\tau_{\min}^{\gamma+1}}
\sup_{t\in[0,T]}
\|\bar{\tau}_{\ell_n}(t,\cdot)
-\bar{\tau}^{*}(t,\cdot)\|_{L^1(0,R)}
\longrightarrow0.
\end{equation*}
By the arbitrariness of $T>0$ and $R>0$, we conclude that $v_{\ell_n}\longrightarrow v^{*}$ in
\(C(\mathbb{R}_{\geq 0};L^1_{\mathrm{loc}}(\mathbb{R}_{\geq 0}))\) as well. Thus the proof is completed.
\end{proof}

\begin{remark}[Convergence at the boundary]
An easy adaption of the argument presented in the proof of \cref{lem:convergence_averages_velocities} also allows us to show that the non-local specific volumes and velocities  converge at \(X=0\) as well,
uniformly on bounded time intervals. Indeed, we recall that
\[
\bar{\tau}_0(t)
=\int_0^\infty\eta(s)\,\tau_{\ell}(t,s)\,\dd s \quad \text{and}
\quad
\bar{\tau}^{*}(t,0)
=\int_0^\infty\eta(s)\,\tau^{*}(t,s)\,\dd s.
\]
Fix \(T>0\). For any \(S>0\), the triangle inequality
and a decomposition of the integral into \((0,S)\) and
\((S,\infty)\) lead us to
\begin{align*}
|\bar{\tau}_0(t)-\bar{\tau}^{*}(t,0)|
&\leq
\int_0^S\eta(s)\,
|\tau_{\ell}(t,s)-\tau^{*}(t,s)|\,\dd s +
\int_S^\infty\eta(s)\,
|\tau_{\ell}(t,s)-\tau^{*}(t,s)|\,\dd s\\
&\leq
\eta(0)\,
\|\tau_{\ell}(t,\cdot)-\tau^{*}(t,\cdot)\|_{L^1(0,S)}
+2\,\tau_{\max}\,\int_S^\infty\eta(s)\,\dd s,
\end{align*}
where the last inequality uses the monotonicity of \(\eta\)
and the uniform bounds on \(\tau_{\ell}\) and \(\tau^{*}\).
Taking the supremum over \(t\in[0,T]\), we obtain
\begin{equation*}
\sup_{t\in[0,T]}
|\bar{\tau}_0(t)-\bar{\tau}^{*}(t,0)| \leq
\eta(0)\sup_{t\in[0,T]}
\|\tau_{\ell}(t,\cdot)-\tau^{*}(t,\cdot)\|_{L^1(0,S)}
+2\,\tau_{\max}\,\int_S^\infty\eta(s)\,\dd s.
\end{equation*}
For every fixed \(S\) and along the sequence $\ell = (\ell_n)$, the first term tends to zero as $n \to \infty$ thanks to
\cref{lem:local_compactness}. Therefore, taking the sequential limit first as $n \to \infty$ and then as $S \to \infty$, we conclude that
\begin{equation}\label{eq:conv_boundary_tau_bar}
\sup_{t\in[0,T]}
|\bar{\tau}_0(t)-\bar{\tau}^{*}(t,0)|
\longrightarrow0
\qquad\text{as }~ n \to \infty.
\end{equation}

Finally, using the constitutive relations
$v_0(t)=w^{*}-P(\bar{\tau}_0(t))$, $v^{*}(t,0)=w^{*}-P(\bar{\tau}^{*}(t,0))$,
and the Lipschitz continuity of \(P\) on
\([\tau_{\min},\tau_{\max}]\) allows to deduce that
\begin{equation}\label{eq:conv_boundary_v}
\sup_{t\in[0,T]}|v_0(t)-v^{*}(t,0)|\leq
\frac{1}{\tau_{\min}^{\gamma+1}}
\sup_{t\in[0,T]}
|\bar{\tau}_0(t)-\bar{\tau}^{*}(t,0)|
\longrightarrow 0,
\end{equation}
whence both convergences hold for every fixed \(T>0\).
\end{remark}

We now use the preceding convergence results to identify
the limiting pair \((\tau^{*},v^{*})\) as a weak solution
of the non-local Lagrangian PDE system
\eqref{eq:LPDE}--\eqref{eq:marker_Lagrange}.

\begin{theorem}[Identification of the limit]
\label{thm:main}
Under the assumptions of \cref{lem:local_compactness},
let \(\tau^{*}\) and \(v^{*}\) be the limits obtained in
\cref{lem:local_compactness} and \cref{lem:convergence_averages_velocities}.
Then, together with the constant marker
\(w(t,X)\equiv w^{*}\), the pair \((\tau^{*},v^{*})\)
is a weak solution of the non-local Lagrangian PDE system
\eqref{eq:LPDE}--\eqref{eq:marker_Lagrange},
with initial specific volume \(\tau^{\mathrm{in}}\) satisfying \eqref{eqn:tau_initial}.
\end{theorem}

\begin{proof}

Assume that $\varphi \in C^\infty_c(\mathbb{R}_{\geq 0} \times \mathbb{R}_{>0})$ with $\mathrm{supp}(\varphi) \subset [0,T] \times [a,b]$ for some fixed $T \in \mathbb{R}_{>0}$ and $a, b \in \mathbb{R}_{>0}$ with $b > a$. For each \(\ell \in \mathbb{R}_{>0}\), define $\varphi_i(t) \coloneqq \varphi(t,i\,\ell)$ for $i \in \mathbb{N}_{0}$ and $t \in \mathbb{R}_{\geq 0}$. We multiply the relation $\dot{\tau}_i = \frac{1}{\ell}\,D_+ v_i$ by $\ell\,\varphi_i(t)$, sum over $i \in \mathbb{N}_{0}$ and integrate the resulting equation over $t \in \mathbb{R}_{\geq 0}$ to obtain
\[
-\int_0^\infty\sum_{i=0}^{\infty}
\ell\,\tau_i(t)\,\dot{\varphi}_i(t)\,\dd t
-\sum_{i=0}^{\infty}\ell\,\tau_i(0)\,\varphi_i(0)
=
\int_0^\infty\sum_{i=0}^{\infty} \varphi_i(t)\,D_+v_i(t)\,\dd t.
\]
In addition, Abel's summation by parts formula gives
\[
\sum_{i=0}^{\infty} \varphi_i(t)\,D_+v_i(t)
=
-v_0(t)\,\varphi_0(t)
-\sum_{i=1}^{\infty}v_i(t)\,D_+\varphi_{i-1}(t).
\]
Since \(\varphi_0(t)=\varphi(t,0)=0\), we conclude that
\begin{equation}\label{eq:IVP}
-\int_0^\infty\sum_{i=0}^{\infty}
\ell\,\tau_i(t)\,\dot{\varphi}_i(t)\,\dd t
-\sum_{i=0}^{\infty}\ell\,\tau_i(0)\,\varphi_i(0)=
-\int_0^\infty\sum_{i=1}^{\infty}
v_i(t)\,D_+\varphi_{i-1}(t)\,\dd t.
\end{equation}

By the definition of the piecewise constant interpolant,
this identity becomes
\begin{equation}\label{eq:IVP2}
-\int_0^\infty\int_0^\infty
\tau_\ell(t,X)\,
\partial_t\varphi(t,\lfloor X\rfloor_\ell)\,\dd X\,\dd t -
\int_0^\infty
\tau_\ell(0,X)\,\varphi(0,\lfloor X\rfloor_\ell)\,\dd X =
-\int_0^\infty\sum_{i=1}^{\infty}
v_i(t)\,D_+\varphi_{i-1}(t)\,\dd t.
\end{equation}

Next, we rewrite the spatial difference of the test function. For each fixed \(t\in \mathbb{R}_{\geq 0}\), a Taylor expansion of $\varphi(t,\cdot)$ around $X = i\,\ell$ yields
\begin{align*}
D_+\varphi_{i-1}(t) =
\varphi(t,i\,\ell)-\varphi(t,(i-1)\,\ell)=
\ell\,\partial_X\varphi(t,i\,\ell)+R_i^\ell(t),
\end{align*}
where $|R_i^{\ell}(t)|\leq \frac{\ell^2}{2}\,\|\partial_{XX} \varphi\|_{L^\infty}$ for all $i \in \mathbb{N}_{0}$ and $t\in \mathbb{R}_{\geq 0}$.
Consequently,
\begin{equation}\label{eq:D+phi}
\begin{aligned}
\sum_{i=1}^{\infty}v_i(t)\,D_+\varphi_{i-1}(t)
&=
\int_\ell^\infty
v_\ell(t,X)\,\partial_X\varphi(t,\lfloor X\rfloor_\ell)
\,\dd X+\sum_{i=1}^{\infty}v_i(t)\,R_i^\ell(t).
\end{aligned}
\end{equation}

Moreover, the remainder \(R_i^\ell(t)\) vanishes whenever
\([(i-1)\,\ell, i\,\ell]\cap[a,b]=\varnothing\) or when $t \notin [0,T]$.
Using the uniform velocity bound
\(0\leq v_i(t)\leq w^{*}\), we obtain
\begin{equation}\label{eq:vanishing_remainder}
\begin{aligned}
\left|\sum_{i=1}^{\infty}v_i(t)R_i^\ell(t)\right|
&\leq
\sum_{\substack{i\geq1\\
[(i-1)\,\ell,i\,\ell]\cap[a,b]\neq\varnothing}}
|v_i(t)|\,|R_i^\ell(t)|\leq
\left(\frac{b-a}{\ell}+2\right)
\frac{w^{*}\ell^2}{2}\,
\|\partial_{XX}\varphi\|_{L^\infty}\\
& = \frac{w^{*}}{2}\,\|\partial_{XX}\varphi\|_{L^\infty}\, ((b-a)\, \ell + 2\,\ell^2),
\end{aligned}
\end{equation}
Thus, it follows that
\[
\int_0^\infty
\left|\sum_{i=1}^{\infty}v_i(t)\,R_i^\ell(t)\right|\,\dd t = \int_0^T
\left|\sum_{i=1}^{\infty}v_i(t)\,R_i^\ell(t)\right|\,\dd t
\longrightarrow0
\qquad\text{as }~\ell\to0.
\]

We now pass to the limit along the subsequence
\((\ell_n)_{n\in\mathbb{N}}\) obtained in
\cref{lem:local_compactness}.
We observe that the fundamental theorem of calculus gives
\[
\left|
\partial_t\varphi(t,\lfloor X\rfloor_{\ell_n})
-\partial_t\varphi(t,X)
\right|
\leq
\ell_n\,\|\partial_{tX}\varphi\|_{L^\infty}
\]
on the support of $\varphi$. Thus,
\begin{align*}
&\left|
\int_0^\infty\int_0^\infty
\tau_{\ell_n}(t,X)\,
\partial_t\varphi(t,\lfloor X\rfloor_{\ell_n})
\,\dd X\,\dd t
-
\int_0^\infty\int_0^\infty
\tau^{*}(t,X)\,\partial_t\varphi(t,X)
\,\dd X\,\dd t
\right|\\
\leq &
\int_0^T\int_a^b
\tau_{\ell_n}(t,X)\,
\left|
\partial_t\varphi(t,\lfloor X\rfloor_{\ell_n})
-\partial_t\varphi(t,X)
\right|\,\dd X\,\dd t\\
& \qquad +
\int_0^T\int_a^b
|\partial_t\varphi(t,X)|\,
|\tau_{\ell_n}(t,X)-\tau^{*}(t,X)|\,\dd X\,\dd t\\
\leq &
T\,(b-a)\,\tau_{\max}\,\ell_n\,
\|\partial_{tX}\varphi\|_{L^\infty} +
T\,\|\partial_t\varphi\|_{L^\infty}
\sup_{t\in[0,T]}
\|\tau_{\ell_n}(t,\cdot)-\tau^{*}(t,\cdot)\|_{L^1(a,b)}
\longrightarrow 0.
\end{align*}
Consequently,
\begin{equation}\label{eq:CV1}
\begin{aligned}
&\int_0^\infty\int_0^\infty
\tau_{\ell_n}(t,X)\,
\partial_t\varphi(t,\lfloor X\rfloor_{\ell_n})
\,\dd X\,\dd t \longrightarrow
\int_0^\infty\int_0^\infty
\tau^{*}(t,X)\,\partial_t\varphi(t,X)\,\dd X\,\dd t \quad \text{ as }~ n \to \infty.
\end{aligned}
\end{equation}

\noindent For the velocity term, note that
\[
\partial_X\varphi(t,\lfloor X\rfloor_{\ell_n})
=\partial_X\varphi(t,0)=0,
\qquad 0\leq X<\ell_n.
\]
Hence, its spatial integral can be extended from
\((\ell_n,\infty)\) to \(\mathbb{R}_{>0}\) without changing
its value. Using \(0\leq v_{\ell_n}\leq w^{*}\), we obtain
\begin{align*}
&\left|
\int_0^\infty\int_{\ell_n}^\infty
v_{\ell_n}(t,X)\,
\partial_X\varphi(t,\lfloor X\rfloor_{\ell_n})
\,\dd X\,\dd t
-
\int_0^\infty\int_0^\infty
v^{*}(t,X)\,\partial_X\varphi(t,X)
\,\dd X\,\dd t
\right|\\
&\quad\leq
T\,(b-a)\,w^{*}\,\ell_n\,
\|\partial_{XX}\varphi\|_{L^\infty} +
T\,\|\partial_X\varphi\|_{L^\infty}\,
\sup_{t\in[0,T]}
\|v_{\ell_n}(t,\cdot)-v^{*}(t,\cdot)\|_{L^1(a,b)}
\longrightarrow0,
\end{align*}
thanks to \cref{lem:convergence_averages_velocities}.
Therefore,
\begin{equation}\label{eq:CV2}
\int_0^\infty\int_{\ell_n}^\infty
v_{\ell_n}(t,X)\,
\partial_X\varphi(t,\lfloor X\rfloor_{\ell_n})
\,\dd X\,\dd t \longrightarrow
\int_0^\infty\int_0^\infty
v^{*}(t,X)\,\partial_X\varphi(t,X)\,\dd X\,\dd t, \quad \text{as }~ n \to \infty.
\end{equation}

\noindent Similarly, the convergence of the cell-average initial
data gives
\begin{align*}
&\left|
\int_0^\infty
\tau_{\ell_n}(0,X)\,\varphi(0,\lfloor X\rfloor_{\ell_n})
\,\dd X
-
\int_0^\infty
\tau^{\mathrm{in}}(X)\,\varphi(0,X)\,\dd X
\right|\\
&\quad\leq
(b-a)\,\tau_{\max}\,\ell_n\,
\|\partial_X\varphi\|_{L^\infty} +
\|\varphi\|_{L^\infty}\,
\|\tau_{\ell_n}(0,\cdot)-\tau^{\mathrm{in}}\|_{L^1(a,b)}
\longrightarrow 0.
\end{align*}
Therefore,
\begin{equation}\label{eq:CV_IC}
\int_0^\infty
\tau_{\ell_n}(0,X)\,\varphi(0,\lfloor X\rfloor_{\ell_n})
\,\dd X
\longrightarrow
\int_0^\infty
\tau^{\mathrm{in}}(X)\,\varphi(0,X)\,\dd X, \quad\text{as }~ n \to \infty .
\end{equation}

Combining \eqref{eq:IVP2} and \eqref{eq:D+phi},
and passing to the limit using the vanishing remainder
and \eqref{eq:CV1}-\eqref{eq:CV_IC}, we obtain
\[
\int_0^\infty\int_0^\infty
\left(
\tau^{*}(t,X)\,\partial_t\varphi(t,X)
-v^{*}(t,X)\,\partial_X\varphi(t,X)
\right)\,\dd X\,\dd t
+
\int_0^\infty
\tau^{\mathrm{in}}(X)\,\varphi(0,X)\,\dd X
=0,
\]
which is the weak formulation of
\(\partial_t \tau^{*}=\partial_X v^{*}\)
with the initial specific volume \(\tau^{\mathrm{in}}\). Finally, we recall from \cref{lem:convergence_averages_velocities} that
\[
v^{*}(t,X)
=
w^{*}
-P\left(
\int_0^\infty\eta(s)\,\tau^{*}(t,X+s)\,\dd s
\right).
\]
Taking \(w(t,X)\equiv w^{*}\), we have
\(\partial_t w=0\), with the initial marker \(w^{*}\).
Thus, the pair \((\tau^{*}(t,X),v^{*}(t,X))\), together with this
constant marker, is indeed a weak solution of
\eqref{eq:LPDE}--\eqref{eq:marker_Lagrange}.
\end{proof}

\subsubsection{From the microscopic model to the non-local macroscopic Eulerian system}
\label{subsec:3.2}

We now rigorously justify the Lagrangian-to-Eulerian
transformation outlined in \cref{sec:3.1.2} in the
many-particle limit. We write $\Delta X=\ell \in \mathbb{R}_{>0}$ and
denote the microscopic
position, velocity, specific volume, and Lagrangian
marker of vehicle $i\in\mathbb N_0$ by
$x_i^{(\ell)}$, $v_i^{(\ell)}$, $\tau_i^{(\ell)}$,
and $w_i^{(\ell)}$, respectively. The functions $\tau_\ell$ and $v_\ell$
are the interpolants defined in
\eqref{eq:interpolated_functions} and \eqref{eq:interpolated_functions_2}.

For the rear vehicle $i=0$, we normalize its initial position at $x_0^{(\ell)}(0)=0$ for every $\ell\in \mathbb{R}_{>0}$,
which is consistent with \eqref{eq:moving_boundary}.
Integrating the relation $\dot x_0^{(\ell)}=v_0^{(\ell)}$ leads us to
\[
x_0^{(\ell)}(t)
=\int_0^t v_0^{(\ell)}(s)\,\dd s,
\qquad t\in \mathbb{R}_{\geq 0}.
\]
Define the discrete Lagrangian-to-Eulerian map by
\begin{equation}\label{eq:discrete_flow}
x_\ell(t,X)
\coloneqq
x_0^{(\ell)}(t)+\int_0^X\tau_\ell(t,Y)\,\dd Y,
\qquad (t,X) \in \mathbb{R}_{\geq 0}^2.
\end{equation}
Since $\tau_\ell$ is constant on each Lagrangian cell
and $\ell\,\tau_k^{(\ell)}=x_{k+1}^{(\ell)}-x_k^{(\ell)}$,
we obtain
\[
\begin{aligned}
x_\ell(t,i\,\ell)
&=x_0^{(\ell)}(t)
+\ell\,\sum_{k=0}^{i-1}\tau_k^{(\ell)}(t)=x_0^{(\ell)}(t)
+\sum_{k=0}^{i-1}
\bigl(x_{k+1}^{(\ell)}(t)-x_k^{(\ell)}(t)\bigr)
=x_i^{(\ell)}(t), \quad  t \in \mathbb{R}_{\geq 0}
\end{aligned}
\]
Thus, $x_\ell(t,\cdot)$ is the continuous, piecewise affine interpolant of the vehicle positions.
By \cref{thm:Lagrangian_wellposedness},
\[
\partial_Xx_\ell(t,X)=\tau_\ell(t,X)
\in[\tau_{\min},\tau_{\max}]
\quad\text{for almost every }X>0.
\]
Integrating these bounds over $[X_1,X_2]$ yields
\[
\tau_{\min}\,(X_2-X_1)
\leq x_\ell(t,X_2)-x_\ell(t,X_1)
\leq\tau_{\max}\,(X_2-X_1),
\qquad 0\leq X_1<X_2.
\]
Consequently,
\[
x_\ell(t,\cdot):
\mathbb{R}_{\geq 0} \longrightarrow[x_0^{(\ell)}(t),\infty)
\]
is a bi-Lipschitz bijection. Its Lipschitz constant and that of its inverse are bounded by $\tau_{\max}$
and $\tau_{\min}^{-1}$, respectively, independently
of $\ell$ and $t$. Introduce the discrete Eulerian-to-Lagrangian map, defined by
\[
\mathcal X_\ell(t,\cdot)
\coloneqq x_\ell(t,\cdot)^{-1}, \quad t \in \mathbb{R}_{\geq 0}.
\]

\noindent Following the transformation in
\eqref{eqn:rho_tau_u_v_W_w}, we define the discrete Eulerian fields by
\begin{equation}\label{eq:discrete_Eulerian_fields}
\rho_\ell(t,y)
\coloneqq
\frac{1}{\tau_\ell(t,\mathcal X_\ell(t,y))},
\qquad
u_\ell(t,y)
\coloneqq
v_\ell(t,\mathcal X_\ell(t,y)), \quad y\geq x_0^{(\ell)}(t), \quad t \in \mathbb{R}_{\geq 0}.
\end{equation}
On each interval
$[x_i^{(\ell)}(t),x_{i+1}^{(\ell)}(t))$, these fields
take the values
\[
\rho_\ell(t,y)=\frac{1}{\tau_i^{(\ell)}(t)},
\qquad
u_\ell(t,y)=v_i^{(\ell)}(t).
\]

Let $\tau^*$ and $v^*$ be the limits obtained in
\cref{lem:local_compactness} and \cref{lem:convergence_averages_velocities}.
Define the limiting boundary position by
\begin{equation}
\label{eqn_x_0}
x_0(t)\coloneqq\int_0^t v^*(s,0)\,\dd s,
\qquad t \in \mathbb{R}_{\geq 0},
\end{equation}
and the limiting Lagrangian-to-Eulerian map by
\begin{equation}\label{eq:limit_flow}
x(t,X)
\coloneqq
x_0(t)+\int_0^X\tau^*(t,Y)\,\dd Y,
\qquad (t,X) \in \mathbb{R}_{\geq0}^2.
\end{equation}
The bounds $\tau_{\min}\leq\tau^*\leq\tau_{\max}$
ensure that, for each fixed $t \in \mathbb{R}_{\geq 0}$,
\[
x(t,\cdot):\mathbb{R}_{\geq 0} \longrightarrow[x_0(t),\infty)
\]
is a bi-Lipschitz bijection as well. Denote its inverse by
\[
\mathcal X(t,\cdot)\coloneqq x(t,\cdot)^{-1}, \quad t \in \mathbb{R}_{\geq 0}.
\]

On the moving domain $\mathcal D_{x_0}$ introduced in
\cref{def:weak_Eulerian_solution}, define the limiting
Eulerian density and velocity by
\begin{equation}\label{eq:limit_Eulerian_fields}
\rho(t,y)
\coloneqq
\frac{1}{\tau^*(t,\mathcal X(t,y))},
\qquad
u(t,y)
\coloneqq
v^*(t,\mathcal X(t,y)).
\end{equation}
The density $\rho$ is understood almost everywhere on
$\mathcal D_{x_0}$, and the associated Eulerian marker
is $W(t,y)\equiv w^*$. The velocity formula also defines
the boundary value via $u(t,x_0(t))=v^*(t,0)$.

We first establish convergence of the discrete coordinate
maps, their inverses, and the associated Eulerian fields.
As a preliminary step, we record a elementary jump estimate for
piecewise constant functions. Together with the uniform
total variation bounds, this estimate controls the error
caused by evaluating the interpolants at different
Lagrangian markers. After establishing the aforementioned convergence guarantees, we verify that the limiting fields form a weak solution in the sense of \cref{def:weak_Eulerian_solution}.

\begin{lemma}[Jump estimate for piecewise constant functions]
\label{lem:piecewise_constant_jump_estimate}
Let $\ell\in\mathbb{R}_{>0}$ and let
$f:\mathbb{R}_{\geq0}\to\mathbb R$ be a piecewise constant function defined by
\[
f(X)=f_i
\quad \text{for $X\in[i\,\ell,(i+1)\,\ell)$},
\qquad i\in\mathbb N_0.
\]
Then for every $\varepsilon\in\mathbb{R}_{\geq0}$ and
$X,Y\in\mathbb{R}_{\geq0}$ satisfying
$|Y-X|\leq\varepsilon$, we have
\[
|f(Y)-f(X)|
\leq
\sum_{j=1}^{\infty}
|f_j-f_{j-1}|\,
\mathbf 1_{\{|X-j\,\ell|\leq\varepsilon\}}.
\]
In particular, the sum only takes into account the jumps at cell boundaries within distance $\varepsilon$ of $X$.
\end{lemma}

\begin{proof}
Suppose without loss of generality that $Y\geq X$, and choose
$p,q\in\mathbb N_0$ such that
\[
X\in[p\,\ell, (p+1)\,\ell)
\quad \text{and} \quad
Y\in[q\,\ell, (q+1)\,\ell).
\]
Then $q\geq p$, and telescoping yields
\[f(Y)-f(X) = f_q-f_p = \sum_{j=p+1}^{q}(f_j-f_{j-1}).\]
If $p=q$, the sum is over the empty set and thus the difference is zero.
Otherwise, each index $j$ appearing in the sum satisfies $X<j\,\ell\leq Y$, whence $
|X-j\ell|\leq Y-X\leq\varepsilon$. By the triangle inequality, we arrive at
\[
|f(Y)-f(X)|
\leq\sum_{j=p+1}^{q}|f_j-f_{j-1}|
\leq\sum_{j=1}^{\infty}
|f_j-f_{j-1}|\,
\mathbf 1_{\{|X-j\ell|\leq\varepsilon\}}.
\]
Thus the proof is completed.
\end{proof}

We now combine the Lagrangian convergence results with
the bounds on the coordinate maps to establish the following convergence guarantees in Eulerian coordinates.

\begin{lemma}[Convergence in Eulerian coordinates]
\label{lem:Eulerian_convergence}
Under the preceding assumptions, let
$\{\ell_n\}_{n\in\mathbb N}$ be the subsequence obtained
in \cref{lem:local_compactness}.
Then, for every $T,R \in \mathbb{R}_{>0}$,
\[
x_{\ell_n}\longrightarrow x
\quad\text{uniformly on }[0,T]\times[0,R]\, \text{ as }\, n \to \infty.
\]
Moreover, for every $T\in\mathbb{R}_{>0}$ and every
compact interval $I\subset\mathbb R$ satisfying
$[0,T]\times I\subset\mathcal D_{x_0}$, the discrete
inverse maps and Eulerian fields are defined on
$[0,T]\times I$ for all sufficiently large $n$, and
\[
\mathcal X_{\ell_n}\longrightarrow\mathcal X
\quad\text{uniformly on }[0,T]\times I,\, \text{ as } n \to \infty.
\]
In addition, the discrete Eulerian densities, velocities,
and mass fluxes converge to their respective limits:
\begin{equation}\label{eq:claimed_conv}
\rho_{\ell_n}\longrightarrow\rho,
\qquad
u_{\ell_n}\longrightarrow u,
\qquad
\rho_{\ell_n}\,u_{\ell_n}\longrightarrow\rho\, u
\quad\text{in }~C([0,T];L^1(I)),\,  \text{ as } n \to \infty.
\end{equation}
\end{lemma}

\begin{proof}

Fix $T\in\mathbb{R}_{>0}$. Since
$x_0^{(\ell_n)}(0)=x_0(0)=0$, the integral formulas
for the boundary positions give
\[
x_0^{(\ell_n)}(t)-x_0(t)
=
\int_0^t
\bigl(v_0^{(\ell_n)}(s)-v^*(s,0)\bigr)\,\dd s,
\qquad t\in[0,T].
\]
Consequently, \eqref{eq:conv_boundary_v} yields
\[
\sup_{t\in[0,T]}
|x_0^{(\ell_n)}(t)-x_0(t)|
\leq
T\sup_{s\in[0,T]}
|v_0^{(\ell_n)}(s)-v^*(s,0)|
\longrightarrow0
\qquad\text{as }n\to\infty.
\]
The definition of the Lagrangian-to-Eulerian maps and
\cref{lem:local_compactness} then gives, for every \(R>0\),
\begin{align*}
&\sup_{\substack{t\in[0,T]\\X\in[0,R]}}
|x_{\ell_n}(t,X)-x(t,X)|\leq
\sup_{t\in[0,T]}|x_0^{(\ell_n)}(t)-x_0(t)|
+
\sup_{t\in[0,T]}
\|\tau_{\ell_n}(t,\cdot)-\tau^{*}(t,\cdot)\|_{L^1(0,R)}
\longrightarrow0.
\end{align*}
This justifies the asserted uniform convergence of the coordinate maps.

Now let $I=[a,b]\subset\mathbb R$ satisfy
$[0,T]\times I\subset\mathcal D_{x_0}$. Since $x_0$
is continuous, we have
\[
\delta\coloneqq
\min_{t\in[0,T]}\bigl(a-x_0(t)\bigr)>0.
\]
Uniform convergence of the boundary positions gives,
for all sufficiently large $n$,
\[
x_0^{(\ell_n)}(t)
\leq x_0(t)+\frac{\delta}{2}
\leq a-\frac{\delta}{2}<a,
\qquad t\in[0,T].
\]
Consequently, for all sufficiently large $n$,
\[
I=[a,b]\subset [x_0^{(\ell_n)}(t),\infty)
\qquad\text{for every }t\in[0,T].
\]
The half-line $[x_0^{(\ell_n)}(t),\infty)$ is exactly the domain of
$\mathcal X_{\ell_n}(t,\cdot)$. Thus,
$\mathcal X_{\ell_n}(t,y)$ is well-defined and nonnegative for every $(t,y)\in[0,T]\times I$, and its compositions with $\tau_{\ell_n}$ and $v_{\ell_n}$
in \eqref{eq:discrete_Eulerian_fields} are also
well-defined. Moreover, $\tau_{\ell_n}\geq\tau_{\min}>0$
ensures that the denominator in the density formula
does not vanish. Hence the discrete inverse maps,
densities, and velocities are defined on
$[0,T]\times I$ for all sufficiently large $n$.

Recall that $\mathcal X(t,\cdot)$ is
$\tau_{\min}^{-1}$-Lipschitz. Since
$\mathcal X(t,x_0(t))=0$, for every
$(t,y)\in[0,T]\times I$ we obtain
\[
\begin{aligned}
0\leq\mathcal X(t,y)
&=\left|
\mathcal X(t,y)-\mathcal X(t,x_0(t))
\right|\leq\frac{y-x_0(t)}{\tau_{\min}} \leq
\frac{b-\min_{s\in[0,T]}x_0(s)}{\tau_{\min}},
\end{aligned}
\]
where the last inequality follows from $y\leq b$ and
$x_0(t)\geq\min_{s\in[0,T]}x_0(s)$.

Taking $R\in\mathbb{R}_{>0}$ larger than this upper bound, which is independently of $n$. Then we have
$\mathcal X(t,y)\in[0,R]$ throughout $[0,T]\times I$.
For all sufficiently large $n$, using
\[
\mathcal X_{\ell_n}\!\left(
t,x_{\ell_n}\bigl(t,\mathcal X(t,y)\bigr)
\right)
=\mathcal X(t,y)
\]
and the $\tau_{\min}^{-1}$-Lipschitz bound for
$\mathcal X_{\ell_n}(t,\cdot)$, we obtain
\[
\begin{aligned}
|\mathcal X_{\ell_n}(t,y)-\mathcal X(t,y)|
&\leq
\frac{1}{\tau_{\min}}\,
\left|y-x_{\ell_n}\bigl(t,\mathcal X(t,y)\bigr)\right|=
\frac{1}{\tau_{\min}}\,
\left|
x\bigl(t,\mathcal X(t,y)\bigr)
-x_{\ell_n}\bigl(t,\mathcal X(t,y)\bigr)
\right|\\
&\leq
\frac{1}{\tau_{\min}}
\sup_{X\in[0,R]}|x_{\ell_n}(t,X)-x(t,X)|.
\end{aligned}
\]
Taking the supremum over $[0,T]\times I$ and using
the uniform convergence of the coordinate maps yields
\[
\begin{aligned}
&\sup_{(t,y)\in[0,T]\times I}
|\mathcal X_{\ell_n}(t,y)-\mathcal X(t,y)|\leq
\frac{1}{\tau_{\min}}
\sup_{(t,X)\in[0,T]\times[0,R]}
|x_{\ell_n}(t,X)-x(t,X)|
\longrightarrow0.
\end{aligned}
\]

We now establish convergence of the Eulerian fields.
By the convergence of the inverse maps, enlarging $R$ if necessary, we can assume that
\[
\mathcal X_{\ell_n}(t,I)\cup\mathcal X(t,I)
\subset(0,R)
\]
for every $t\in[0,T]$ and all sufficiently large $n$.
Set
\[
\varepsilon_n\coloneqq
\sup_{(t,y)\in[0,T]\times I}
|\mathcal X_{\ell_n}(t,y)-\mathcal X(t,y)|
\longrightarrow0.
\]
The uniform initial total-variation bound and
\cref{prop:BV_estimates} yield a constant $V_T<\infty$
such that
\[
\sup_n\sup_{t\in[0,T]}
\operatorname{TV}\bigl(\tau_{\ell_n}(t,\cdot)\bigr)
\leq V_T.
\]

Since $s\mapsto1/s$ is $\tau_{\min}^{-2}$-Lipschitz
on $[\tau_{\min},\tau_{\max}]$, the definition of the density field in \eqref{eq:discrete_Eulerian_fields}
and the triangle inequality allow us to estimate
\[
\begin{aligned}
 \|\rho_{\ell_n}(t,\cdot)-\rho(t,\cdot)\|_{L^1(I)} & \leq
\frac{1}{\tau_{\min}^2}
\int_I
\left|
\tau_{\ell_n}\bigl(t,\mathcal X_{\ell_n}(t,y)\bigr)
-\tau_{\ell_n}\bigl(t,\mathcal X(t,y)\bigr)
\right|\,\dd y\\
&\qquad+
\frac{1}{\tau_{\min}^2}
\int_I
\left|
\tau_{\ell_n}\bigl(t,\mathcal X(t,y)\bigr)
-\tau^*\bigl(t,\mathcal X(t,y)\bigr)
\right|\,\dd y.
\end{aligned}
\]
For the second integral, the change of variables
$y=x(t,X)$ with $\dd y=\tau^*(t,X)\,\dd X$ yields
\[
\begin{aligned}
\int_I
\left|
\tau_{\ell_n}\bigl(t,\mathcal X(t,y)\bigr)
-\tau^*\bigl(t,\mathcal X(t,y)\bigr)
\right|\,\dd y & =
\int_{\mathcal X(t,I)}
|\tau_{\ell_n}(t,X)-\tau^*(t,X)|
\tau^*(t,X)\,\dd X \\
&\leq
\tau_{\max}
\|\tau_{\ell_n}(t,\cdot)-\tau^*(t,\cdot)\|_{L^1(0,R)}.
\end{aligned}
\]

To estimate the first integral, we apply
\cref{lem:piecewise_constant_jump_estimate} to
$f=\tau_{\ell_n}(t,\cdot)$ with mesh size $\ell_n$.
Since
\[
|\mathcal X_{\ell_n}(t,y)-\mathcal X(t,y)|
\leq\varepsilon_n,
\qquad (t,y)\in[0,T]\times I,
\]
\cref{lem:piecewise_constant_jump_estimate} implies
\[
\begin{aligned}
&\left|
\tau_{\ell_n}\bigl(t,\mathcal X_{\ell_n}(t,y)\bigr)
-\tau_{\ell_n}\bigl(t,\mathcal X(t,y)\bigr)
\right| \leq
\sum_{j=1}^{\infty}
\left|
\tau_j^{(\ell_n)}(t)-\tau_{j-1}^{(\ell_n)}(t)
\right|
\mathbf 1_{\{
|\mathcal X(t,y)-j\,\ell_n|\leq\varepsilon_n
\}}.
\end{aligned}
\]
Since $x(t,\cdot)$ is $\tau_{\max}$-Lipschitz,
\[
|\mathcal X(t,y)-j\ell_n|\leq\varepsilon_n
\quad\Longrightarrow\quad
|y-x(t,j\,\ell_n)|\leq\tau_{\max}\,\varepsilon_n.
\]
Thus, each indicator is supported on a set of
Lebesgue measure at most $2\,\tau_{\max}\,\varepsilon_n$.
Integrating and summing the absolute jumps, we obtain
\[
\begin{aligned}
\int_I
\left|
\tau_{\ell_n}\bigl(t,\mathcal X_{\ell_n}(t,y)\bigr)
-\tau_{\ell_n}\bigl(t,\mathcal X(t,y)\bigr)
\right|\,\dd y & \leq
2\,\tau_{\max}\,\varepsilon_n
\sum_{j=1}^{\infty}
|\tau_j^{(\ell_n)}(t)-\tau_{j-1}^{(\ell_n)}(t)| \\
& =
2\,\tau_{\max}\,\varepsilon_n\,
\operatorname{TV}\bigl(\tau_{\ell_n}(t,\cdot)\bigr)
\leq 2\,\tau_{\max}\,V_T\,\varepsilon_n.
\end{aligned}
\]
Combining the aforementioned estimates gives rise to
\[
\begin{aligned}
&\sup_{t\in[0,T]}
\|\rho_{\ell_n}(t,\cdot)-\rho(t,\cdot)\|_{L^1(I)} \leq
\frac{\tau_{\max}}{\tau_{\min}^2}
\sup_{t\in[0,T]}
\|\tau_{\ell_n}(t,\cdot)-\tau^*(t,\cdot)\|_{L^1(0,R)}
+
\frac{2\,\tau_{\max}\,V_T}{\tau_{\min}^2}\,\varepsilon_n
\longrightarrow0,
\end{aligned}
\]
where we invoked \cref{lem:local_compactness}.

For the velocities, we recall that averaging with nonnegative and normalized
weights can not increase total variation. Indeed, since each
jump of $\bar\tau_{\ell_n}$ is a weighted sum of jumps of $\tau_{\ell_n}$, taking absolute values and summing over the cell indices gives
\[
\operatorname{TV}\bigl(\bar\tau_{\ell_n}(t,\cdot)\bigr)
\leq
\operatorname{TV}\bigl(\tau_{\ell_n}(t,\cdot)\bigr).
\]
Since $v_{\ell_n}=w^*-P(\bar\tau_{\ell_n})$ and
$|P'(\tau)|\leq\tau_{\min}^{-\gamma-1}$ on
$[\tau_{\min},\tau_{\max}]$, it follows that
\[
\sup_{t\in [0,T]}\operatorname{TV}\bigl(v_{\ell_n}(t,\cdot)\bigr)
\leq
\frac{1}{\tau_{\min}^{\gamma+1}}\sup_{t\in [0,T]}
\operatorname{TV}\bigl(\tau_{\ell_n}(t,\cdot)\bigr)
\leq
\frac{V_T}{\tau_{\min}^{\gamma+1}}.
\]
Applying the preceding composition estimate with
$\tau_{\ell_n}$ and $\tau^*$ replaced by $v_{\ell_n}$
and $v^*$, we deduce that
\[
\sup_{t\in[0,T]}
\|u_{\ell_n}(t,\cdot)-u(t,\cdot)\|_{L^1(I)}
\leq
\tau_{\max}\sup_{t\in[0,T]}
\|v_{\ell_n}(t,\cdot)-v^*(t,\cdot)\|_{L^1(0,R)}
+
\frac{2\,\tau_{\max}\,V_T}{\tau_{\min}^{\gamma+1}}\,
\varepsilon_n
\longrightarrow 0
\]
thanks to \cref{lem:convergence_averages_velocities}.

\noindent The density and velocity bounds imply
\[
\max\{|\rho_{\ell_n}|,|\rho|\} \leq\tau_{\min}^{-1}
\quad \text{and} \quad
\max\{|u_{\ell_n}|,|u|\}\leq w^*+P(\tau_{\min}).
\]
Therefore,
\[
\begin{aligned}
\sup_{t\in[0,T]}
\|\rho_{\ell_n}(t,\cdot)\,u_{\ell_n}(t,\cdot)
-\rho(t,\cdot)\,u(t,\cdot)\|_{L^1(I)}& \leq
(w^*+P(\tau_{\min}))\sup_{t\in[0,T]}
\|\rho_{\ell_n}(t,\cdot)-\rho(t,\cdot)\|_{L^1(I)}\\
&\qquad+
\frac{1}{\tau_{\min}}\sup_{t\in[0,T]}
\|u_{\ell_n}(t,\cdot)-u(t,\cdot)\|_{L^1(I)}
\longrightarrow0.
\end{aligned}
\]

Finally, for each sufficiently large but fixed $n$, only finitely many physical cells intersect $I$ during
$[0,T]$, because their lengths are bounded below by
$\ell_n\,\tau_{\min}$ and $x_0^{(\ell_n)}$ is bounded on $[0,T]$. The cell endpoints and the density and
velocity values on each cell depend continuously on
time. Hence
\[
\rho_{\ell_n},\quad u_{\ell_n},\quad
\rho_{\ell_n\,}u_{\ell_n}
\in C([0,T];L^1(I)).
\]
Since the preceding convergences are uniform in time, the desired results \eqref{eq:claimed_conv} follow and the proof is completed.
\end{proof}

We now identify the limits in \cref{lem:Eulerian_convergence}
as a weak Eulerian solution. To this end, we verify
the weak mass conservation identity, the non-local constitutive relation,
and the moving-boundary condition, with the initial density
obtained from the initial specific volume.

\begin{theorem}[The Eulerian limit is a weak solution]
\label{thm:micro_to_macro_in_Eulerian}
Under the preceding assumptions, let $(\rho,u)$ be
the limiting Eulerian fields defined in
\eqref{eq:limit_Eulerian_fields}.
Then the triple $(\rho,W,x_0)$, with $W\equiv w^*$,
is a weak Eulerian solution of
\eqref{eq:EPDE}--\eqref{eq:marker_Euler}
on $\mathcal D_{x_0}$ in the sense of
\cref{def:weak_Eulerian_solution},
with initial data $(\rho^{\mathrm{in}},w^*,0)$, where
\[
\rho^{\mathrm{in}}(y)
\coloneqq
\frac{1}{\tau^{\mathrm{in}}(\mathcal X(0,y))},
\quad
\text{for almost every }y\in\mathbb{R}_{>0}.
\]
\end{theorem}
\begin{proof}
The bounds on $\tau^*$ and normalization of $\eta$ imply $\tau_{\min}\leq\bar\tau^*(t,X)\leq\tau_{\max}$.
Since $w^*\geq P(\tau_{\min})$ and $P$ is positive
and decreasing, the associated velocity satisfies
\[
0\leq v^*(t,X)
=w^*-P(\bar\tau^*(t,X))
\leq w^*.
\]
Consequently, the definition of $x_0$ as in \cref{eqn_x_0} implies
\[
x_0\in W^{1,\infty}_{\mathrm{loc}}(\mathbb{R}_{\geq 0}) \quad \text{and}
\quad x_0(0)=0.
\]
Moreover, the change of coordinates in
\eqref{eq:limit_Eulerian_fields} preserves the
specific-volume bounds, hence
\[
\frac{1}{\tau_{\max}}
\leq\rho(t,y)\leq\frac{1}{\tau_{\min}}
\quad\text{for almost every }(t,y)\in\mathcal D_{x_0}.
\]
The initial density satisfies the same bounds because
$\tau^*(0,\cdot)=\tau^{\mathrm{in}}$ and the initial
coordinate map is bi-Lipschitz.

Next, we investigate the time derivative of the coordinate map. The weak Lagrangian equation
$\partial_t\tau^*=\partial_Xv^*$, together with the
spatial Lipschitz regularity of $v^*$, gives
\[
\partial_t\left(\int_0^X\tau^*(t,Y)\,\dd Y\right)
=v^*(t,X)-v^*(t,0)
\]
in the distributional sense.
Thanks to \eqref{eq:limit_flow} and the definition of $x_0$, we obtain
\[
\partial_t x(t,X)=v^*(t,X)
=u(t,x(t,X))
\]
in the distributional sense and almost everywhere.
Together with $\partial_Xx=\tau^*$, the uniform bounds on $\tau^*$ and $v^*$ imply that $x$ is locally Lipschitz in $(t,X)$.

We now verify the non-local constitutive relation.
For almost every fixed $t$, let $X \in \mathbb{R}_{\geq 0}$ and set
$y=x(t,X)$. For $Y\geq X$, the change of variables
$\xi=x(t,Z)$ leads us to
\[
\begin{aligned}
\int_y^{x(t,Y)}\rho(t,\xi)\,\dd\xi
&=\int_X^Y
\rho(t,x(t,Z))\,\tau^*(t,Z)\,\dd Z=Y-X.
\end{aligned}
\]
Since $x(t,Y)\to\infty$ as $Y\to\infty$, substituting
$z=x(t,Y)$ in the non-local integral yields
\[
\mathcal H_\eta[\rho](t,y)
=\int_y^\infty
\eta\left(\int_y^z\rho(t,\xi)\,\dd\xi\right)\,\dd z =\int_X^\infty
\eta(Y-X)\,\tau^*(t,Y)\,\dd Y =\bar\tau^*(t,X).
\]
Hence
\[
u(t,y)
=v^*(t,X)
=w^*-P\bigl(\mathcal H_\eta[\rho](t,y)\bigr),
\]
which verifies \eqref{eq:marker_Euler} with $W\equiv w^*$.
Taking $X=0$ also shows that the boundary velocity
defined by this non-local formula satisfies
\[
u(t,x_0(t))=v^*(t,0)
\quad\text{for almost every }t \in \mathbb{R}_{\geq 0}.
\]
Therefore,
\[
x_0(t)=\int_0^t u(s,x_0(s))\,\dd s,
\qquad t \in \mathbb{R}_{\geq 0}.
\]
In addition, the equation satisfied the marker holds automatically because $W\equiv w^*$.

It remains to verify the mass conservation property in the weak form.
Let $\varphi\in C_c^1([0,\infty)\times\mathbb R)$.
The chain rule along the trajectories gives
\[
\frac{\dd}{\dd t}\varphi(t,x(t,X))
=
\partial_t\varphi(t,x(t,X))
+v^*(t,X)\,\partial_y\varphi(t,x(t,X))
\]
for almost every $(t,X)$.
The compact support of $\varphi$ and the lower bound $x(t,X)\geq x_0(t)+\tau_{\min}\,X$
ensure that the aforementioned composition and its time derivative
vanish for sufficiently large $X$, uniformly over
the time support of $\varphi$.

Using $y=x(t,X)$ and
$\rho(t,x(t,X))\,\tau^*(t,X)=1$, we obtain
\[
\begin{aligned}
&\int_0^\infty\int_{x_0(t)}^\infty
\rho(t,y)
\left(
\partial_t\varphi(t,y)
+u(t,y)\,\partial_y\varphi(t,y)
\right)\,\dd y\,\dd t\\
&\qquad =
\int_0^\infty\int_0^\infty
\left(
\partial_t\varphi(t,x(t,X))
+v^*(t,X)\,\partial_y\varphi(t,x(t,X))
\right)\,\dd X\,\dd t\\
&\qquad=
\int_0^\infty\int_0^\infty
\frac{\dd}{\dd t}\varphi(t,x(t,X))\,\dd X\,\dd t =
-\int_0^\infty\varphi(0,x(0,X))\,\dd X.
\end{aligned}
\]
Finally, since $x(0,X)=\int_0^X\tau^{\mathrm{in}}(Y)\,\dd Y$,
the change of variables $y=x(0,X)$ and the
definition of $\rho^{\mathrm{in}}$ allow us to obtain
\[
\int_0^\infty\varphi(0,x(0,X))\,\dd X
=
\int_0^\infty
\rho^{\mathrm{in}}(y)\,\varphi(0,y)\,\dd y.
\]
Consequently, we deduce that
\[
\begin{aligned}
&\int_0^\infty\int_{x_0(t)}^\infty
\rho(t,y)
\left(
\partial_t\varphi(t,y)
+u(t,y)\,\partial_y\varphi(t,y)
\right)\,\dd y\,\dd t+
\int_0^\infty
\rho^{\mathrm{in}}(y)\,\varphi(0,y)\,\dd y
=0.
\end{aligned}
\]
As all conditions in \cref{def:weak_Eulerian_solution}
are satisfied, the proof is completed.
\end{proof}
\begin{remark}
The preceding theorem also establishes the existence of weak
solutions to the non-local Eulerian system
\eqref{eq:EPDE}--\eqref{eq:marker_Euler}
for the equal-marker initial data considered above.
The boundary of the represented traffic region satisfies
\[
\dot x_0(t)=u(t,x_0(t))=v^*(t,0)
\quad\text{for almost every }t\in\mathbb R_{>0},
\]
where the boundary velocity is determined by the non-local constitutive relation \eqref{eqn_u_P}.
Since the boundary moves with the traffic, the relative mass flux across it vanishes. Consequently, no additional
boundary terms appear in \eqref{eq:weak_form_Euler}.
\end{remark}

\section{Numerical simulation}
\label{sec_num}

We solve the non-local macroscopic system in Lagrangian coordinates \eqref{eq:LPDE} using the explicit first-order upwind finite difference scheme proposed in \cite{ChiarelloEtAl2020}. The specific volume $\tau$ is updated over a discrete grid with spatial step $\Delta X$ according to the upwind flux formulation:
\begin{equation*}
    \tau_j^{n+1} = \tau_j^n + \frac{\Delta t}{\Delta X} (v_{j+1}^n - v_j^n)
\end{equation*}
where $\tau_j^n$ represents the specific volume and $v_j^n$ represents the velocity of the $j$-th vehicle at time step $n$ defined as:
\begin{equation*}
    v_j^n = w^* - P(\bar{\tau}_j^n)
\end{equation*}
where $w^*$ is defined in Table~\ref{tab:odeparams}.

The non-local specific volume $\bar{\tau}_j^n$ is evaluated using a discrete forward convolution over the downstream cells:
\begin{equation*}
    \bar{\tau}_j^n = \sum_{k=0}^{K-1} \eta_k \tau_{j+k}^n
\end{equation*}
where the kernel $\eta(s)$ is defined in Table~\ref{tab:odeparams}.

Time integration is performed using an adaptive time step $\Delta t$ constrained by the CFL condition where the maximum characteristic wave speed is computed by $\max\limits_{\bar\tau}\vert{}P'(\bar{\tau})\vert{}$ and $P'(\bar\tau) = -1/\bar\tau^2$. Thus, we require that $\Delta t \leq (\Delta X / \max\limits_{\bar\tau}\vert{}P'(\bar{\tau})\vert{})$.

In Lagrangian space, the upwind direction refers to the leader cell $j+1$. For the downstream boundary conditions, the ghost vehicles are initialized with a specific volume $\tau_{max}$ as defined in Table~\ref{tab:odeparams} and the corresponding velocity $v_{ghost} = w^* - P(\tau_{max})$.

\begin{figure}[htbp]
  \centering
  \subcaptionbox*{}[0.48\textwidth]{
    \includegraphics[width=\linewidth]{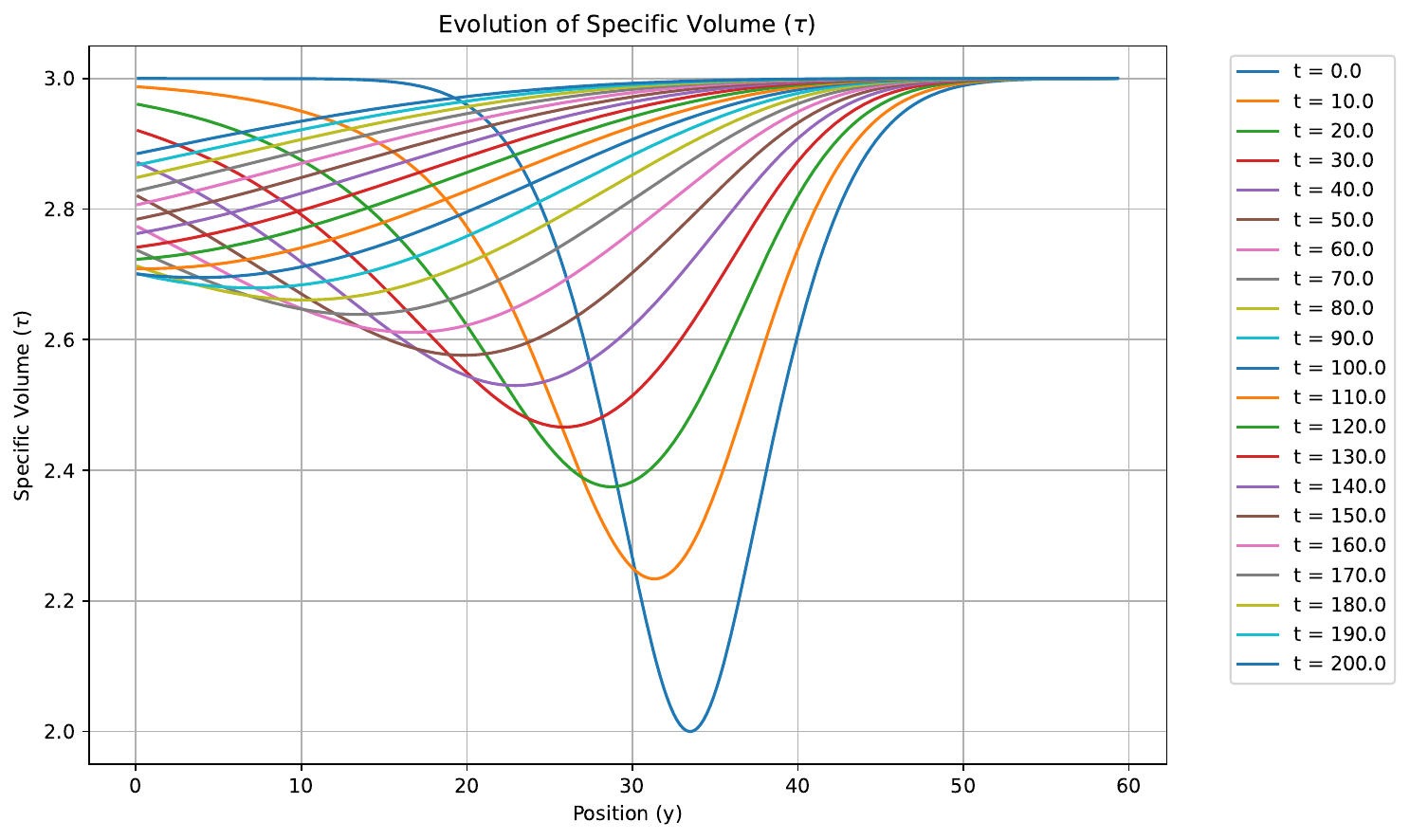}
  }
  \hfill
  \subcaptionbox*{}[0.48\textwidth]{
    \includegraphics[width=\linewidth]{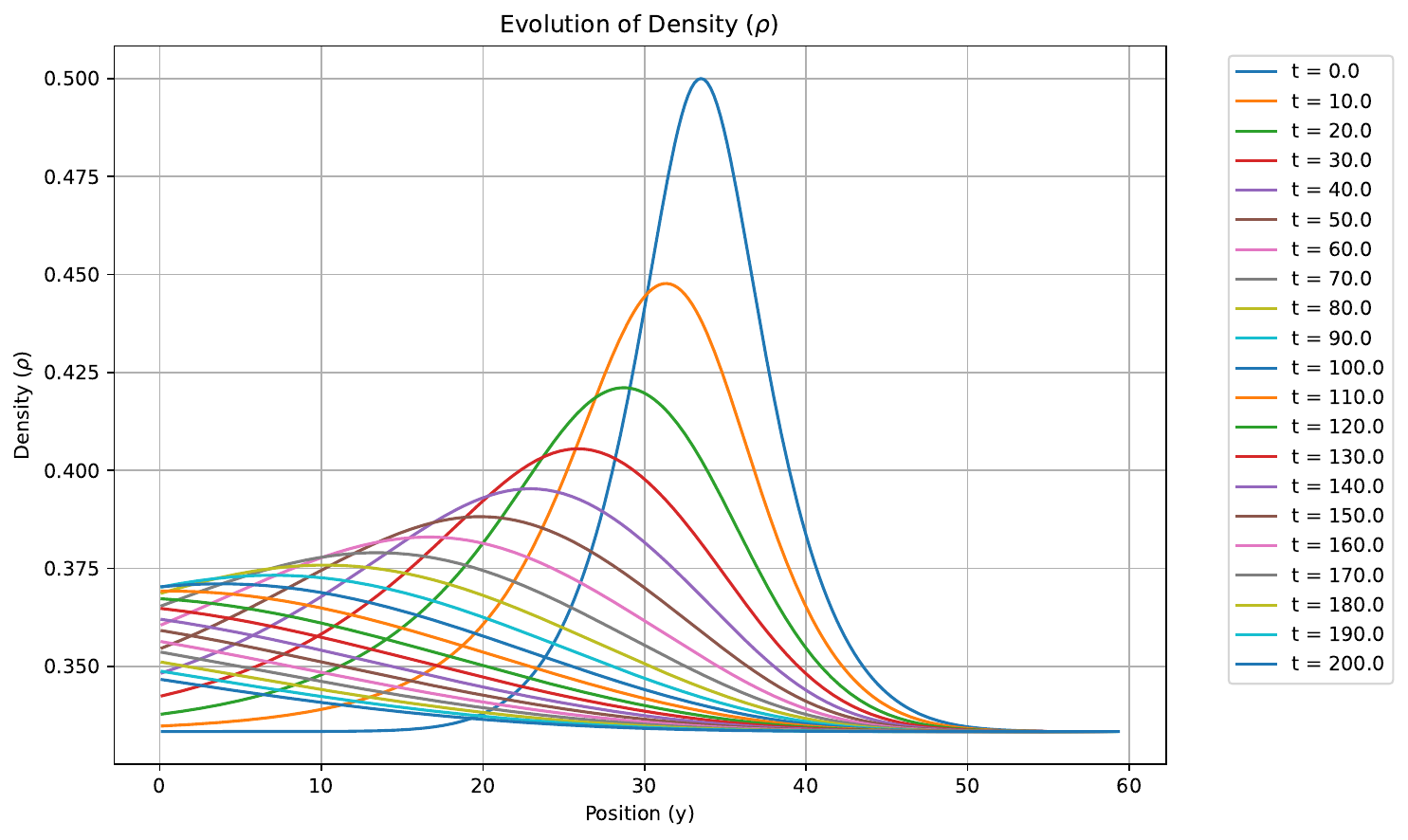}
  }
  \caption{Evolution of specific volume $\tau$ and density $\rho$ in the macroscopic model.}
  \label{fig:taurho}
\end{figure}

\label{subsec:macroevo}
To visualize the effects of congested traffic in the macroscopic model, we initialize the specific volume with:
\begin{equation*}
    \tau(X, 0) = 3.0 - \exp\left(-\left(\frac{X - 12.0}{3.0}\right)^2\right)
\end{equation*}
with a total simulation run length of $T_{final} = 200.0$. While we discretized and solved the system in the Lagrangian space, the results are mapped to physical Eulerian positions ($y$) for visualization and can be found in Figure~\ref{fig:taurho}.

To verify the implementation of the upwind scheme, we generate a high-resolution reference solution on a fine grid size with $\Delta X_{ref} = 10^{-2} \cdot 2^{-5}$. We then execute the scheme across a sequence of coarse grids where $\Delta X = 10^{-2} \cdot 2^{-n}, \, n = 0, \dots, 4$. For each two successive grid resolutions with corresponding $L_1$ errors $E_i$ and $E_{i+1}$, the Empirical Order of Convergence (EOC) is formulated as:
\begin{equation*}
    \text{EOC} = \log_2\left(\frac{E_i}{E_{i+1}}\right).
\end{equation*}
The results in Table~\ref{tab:pdeconverge} demonstrate that the macroscopic scheme converges.
\begin{table}[h!]
\centering
\begin{tabular}{c|ccccc}
\hline
$n$ & 0 & 1 & 2 & 3 & 4 \\
\hline
\textbf{L$^1$-error} & 8.98e-2 & 4.48e-2 & 2.22e-2 & 1.10e-2 & 5.35e-3 \\
EOC & - & 1.004 & 1.009 & 1.019 & 1.038 \\
\hline
\end{tabular}
\caption{$L^1$ error and EOC for $\tau$.}
\label{tab:pdeconverge}
\end{table}

The convergence of the microscopic system to the continuous macroscopic PDE is verified by solving the microscopic model across a sequence of increasing resolutions. Following the same experimental setup outlined in Figure~\ref{fig:tautime}, we solve the discrete Lagrangian ODE system \eqref{eq:EODEs} across an increasing number of vehicles $N$. Both the microscopic and macroscopic models are initialized with the identical initial condition given in subsection \ref{subsec:macroevo}. We choose $t=30.0$ to analyze the observed convergence.

\begin{figure}[htbp]
  \centering
  \subcaptionbox*{}[0.48\textwidth]{
    \includegraphics[width=\linewidth]{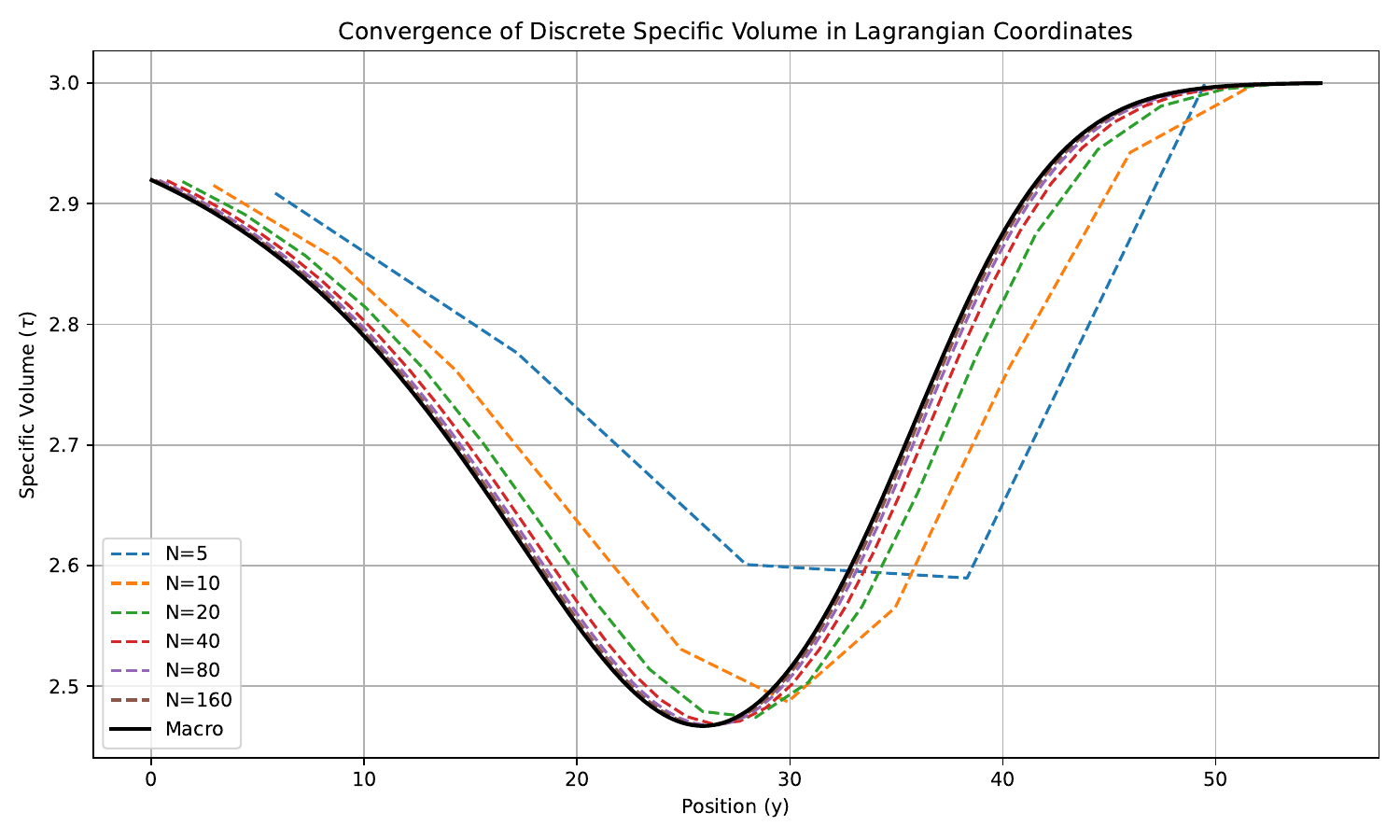}
  }
  \hfill
  \subcaptionbox*{}[0.48\textwidth]{
    \includegraphics[width=\linewidth]{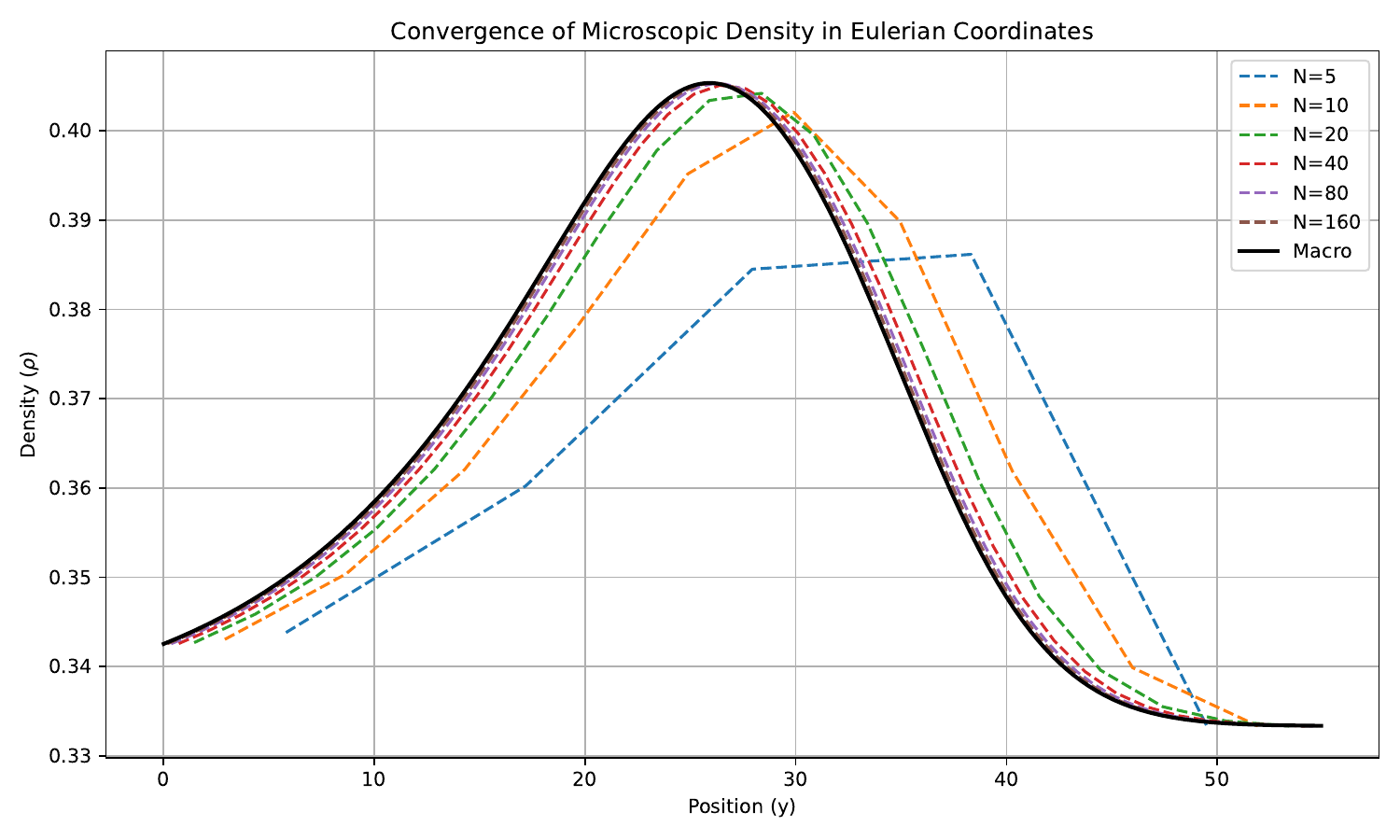}
  }
  \caption{Convergence of the microscopic solution for different $N$ to the macroscopic model.}
  \label{fig:odepde}
\end{figure}

In Figure~\ref{fig:odepde}, we display microscopic and macroscopic solutions in both Lagrangian and Eulerian coordinates. As demonstrated, the microscopic model converges to the macroscopic model.

\section{Conclusion}
\label{sec:future_work}

This work presents the derivation and analysis of a second-order and non-local microscopic car-following model formulated as a coupled system of nonlinear ODEs. By incorporating downstream traffic information into the acceleration mechanism, the model captures nonlocal collective behavior. We established the well-posedness of both the microscopic ODE system and its macroscopic continuum limit, and we rigorously justified the micro-to-macro passage to the macroscopic PDE system in both Lagrangian and Eulerian coordinates as the common vehicle length vanishes. Moreover, numerical experiments are provided to validate our theoretical results.

Lastly, we also we highlight several promising directions for future work:
\begin{itemize}
     \item \emph{Heterogeneous Lagrangian markers.}
    Extend the analysis to vehicle-dependent conserved
    markers, allowing heterogeneous free-flow velocities.
    The main challenge is to obtain spacing estimates
    that ensure global well-posedness and collision
    avoidance without relying on the equal-marker
    assumption.

    \item \emph{Nonlocal optimal-velocity relaxation.}
    Introduce a nonlocal optimal-velocity relaxation
    term alongside the nonlocal follow-the-leader
    interaction and study well-posedness, collision
    avoidance, and the corresponding many-particle limit.

    \item \emph{Macroscopic uniqueness and stability.}
    Establish uniqueness and stability of the limiting
    weak solutions to upgrade subsequential convergence
    to convergence of the full family.
    Under additional regularity assumptions, quantitative
    stability and consistency estimates might also
    yield error bounds and convergence rates.

    \item \emph{Singular nonlocal-to-local limit.}
    Study the limit as the interaction range tends to
    zero and its relationship with local traffic models.
    Estimates uniform in both the vehicle length and
    the interaction range would help determine whether
    this limit commutes with the many-particle limit.

    \item \emph{Model comparison and empirical validation.}
Compare the macroscopic model with existing traffic models,
focusing on predicted density and velocity profiles and
the propagation of traffic disturbances.
Calibrate the model parameters and nonlocal interaction
kernel using experimental traffic data, and assess
predictive accuracy on independent traffic data.
\end{itemize}

\section*{Acknowledgments}
Fei Cao, Xiaoqian Gong, and Jeffrey Sheng were supported by the
National Science Foundation under Grant No.~DMS-2418971.
Xiaoqian Gong thanks Michael Herty for his hospitality during a
research visit to RWTH Aachen University. The authors also thank
Alexander Keimer for helpful discussions.
\bibliographystyle{plain}
\bibliography{references.bib}
\end{document}